\documentclass[11pt,a4paper]{amsart}
\usepackage{amsmath,amssymb,mathrsfs}
\usepackage{enumitem}
\usepackage{color}
\usepackage[hidelinks]{hyperref}

\newtheorem{theorem}{Theorem}[section]
\newtheorem*{theorem*}{Theorem}
\newtheorem{lemma}[theorem]{Lemma}
\newtheorem{proposition}[theorem]{Proposition}
\newtheorem{corollary}[theorem]{Corollary}
\newtheorem{mainthm}{Theorem}

\theoremstyle{definition}
\newtheorem{definition}[theorem]{Definition}
\newtheorem{example}[theorem]{Example}
\newtheorem{question}{Question}
\theoremstyle{remark}

\numberwithin{equation}{section}

\newcommand{\restr}{\mathord\upharpoonright}

\DeclareRobustCommand{\resultref}[1]{\textcolor{blue}{\ref{#1}}}
\let\lemref\resultref

\hypersetup{pdftitle={Dichotomies for Compatibility in Borel Posets},
  pdfauthor={Jialiang He, Guangyin Ma, and Yinhe Peng}}

\begin{document}

\title{Dichotomies for Compatibility in Borel Posets}

\author{Jialiang He}
\address[Jialiang He]{School of Mathematics, Sichuan University,
Chengdu 610064, P. R. China}
\email{jialianghe@scu.edu.cn}

\author{Guangyin Ma}
\address[Guangyin Ma]{School of Mathematics, Sichuan University,
Chengdu 610064, P. R. China}
\email{guangyinma@foxmail.com}

\author{Yinhe Peng}
\address[Yinhe Peng]{Academy of Mathematics
and Systems Science, Chinese Academy of Sciences, Beijing, P. R. China}
\email{pengyinhe@amss.ac.cn}

\date{}

\begin{abstract}
Harrington, Marker, and Shelah proved that a Borel poset has a
countable cover by Borel chains if and only if it has no perfect set
of pairwise incomparable elements.
Motivated by $\sigma$-linkedness and $\sigma$-centeredness
in forcing, we study analogous questions for compatibility
in Borel posets.
We prove three dichotomies.
\begin{enumerate}
\item For each $2\leq n<\omega$, a Borel poset $P$ with Borel
$n$-ary compatibility has no countable Borel cover by $n$-linked sets
if and only if there is a continuous injection from a fixed Borel poset
$\mathbb P_n$ into $P$ that preserves finite incompatibility, i.e., sends finite sets with no common lower bound
to sets with no common lower bound.
\item A Borel poset $P$ with Borel compatibility in every finite
arity has no countable Borel cover by centered sets if and only if
there is a continuous injection from a fixed Borel poset
$\mathbb P_\ast$ into $P$ preserving finite incompatibility.
\item A Borel poset has no perfect set of pairwise incompatible
elements if and only if every perfect subset contains a perfect centered
subset.
\end{enumerate}
\end{abstract}
\maketitle

\section{Introduction}\label{sec:introduction}
Dilworth's decomposition theorem is a classical min--max result in
finite combinatorics. It identifies the minimum number of chains needed to
partition a finite poset with the maximum size of a set of pairwise
incomparable elements~\cite[Theorem~1.1]{D1950}.

In descriptive set theory, the corresponding question is how many Borel chains are needed to cover a Borel poset.
Kada~\cite[Theorem~$1'$]{Kada1989} showed that for
each $k\geq1$, a Borel poset can be covered by at most $k$ Borel
chains if and only if it contains no $k+1$ pairwise incomparable
elements. For countable covers, Harrington, Marker, and
Shelah~\cite[Theorem~5.1]{HMS1988} proved that a Borel poset can be
covered by countably many Borel chains if and only if it contains no
perfect set of pairwise incomparable elements. 

We now turn to covers of posets in forcing, where the relevant
notion is incompatibility rather than incomparability.
Two conditions $p$ and $q$ are compatible if they have a common
extension, that is, there exists $r$ such that
$r\leq p$ and $r\leq q$.
For example, in the
poset of finite partial functions from $\omega$ to $2$ ordered by
reverse inclusion, $p$ and $q$ are compatible exactly when they agree on
$\operatorname{dom}(p)\cap\operatorname{dom}(q)$. In that case $p\cup q$
extends both $p$ and $q$, even if they are incomparable.

Many chain conditions in forcing are of the following
form. Given a compatibility condition $\Phi$, a poset
$P$ is said to be \emph{$\sigma$-$\Phi$} if
$P=\bigcup_{m\in\omega}A_m$, where each $A_m$
satisfies $\Phi$. The investigation of such covers dates back to the 1940s
work of Horn and Tarski on measures in Boolean algebras~\cite{HT}.
For the solution of their problem on the $\sigma$-finite
and $\sigma$-bounded chain conditions, see
Th\"ummel~\cite{Thummel} and, for a Borel example,
Todor\v{c}evi\'c~\cite{Todorcevic2014}.

We focus on two compatibility conditions that arise in the study of
fragments of Martin's axiom~\cite{Fremlin,Barnett}. For a survey,
see Bagaria~\cite{Bagaria}. Let $P$ be a poset and $A\subseteq P$.
\begin{itemize}[nosep]
\item $A$ is \emph{$n$-linked} if every subset of $A$ of size at most
$n$ has a common lower bound in $P$, where $2\leq n<\omega$;
\item $A$ is \emph{centered} if every finite subset of $A$ has a common
lower bound in $P$.
\end{itemize}
Every chain is centered, since each nonempty finite subset of a chain
has a least element.

For a Borel poset $P$, we ask when $P$ can be covered by countably
many Borel $n$-linked sets, for a fixed $2\leq n<\omega$, and when
it can be covered by countably many Borel centered sets.

Let $P$ and $Q$ be posets. A map $f\colon Q\to P$
\emph{preserves finite incompatibility} if,
for every finite $a\subseteq Q$ with no common lower bound in $Q$,
the set $f[a]$ has no common lower bound in $P$.
Under such a map, the preimage of an $n$-linked set is $n$-linked
and the preimage of a centered set is centered. If $f$ is Borel,
a countable Borel cover $P=\bigcup_{m\in\omega} A_m$ of either kind
therefore yields a cover $Q=\bigcup_{m\in\omega} f^{-1}[A_m]$ of the
same kind.

For either covering property, we call a Borel poset $Q$ an
\emph{obstruction} for $P$ if $Q$ has no such cover and there is a
Borel map from $Q$ to $P$ preserving finite incompatibility.
The following question arises naturally.

\begin{question}
For each of these covering properties, is there a
countable family $\mathcal F$ of Borel posets such that
every Borel poset without such a cover has an obstruction
in $\mathcal F$? In particular, is there a least obstruction?
\end{question}

Since every perfect set contains a Cantor set, the theorem of
Harrington, Marker, and Shelah suggests $(2^\omega,=)$ as a
candidate for a least obstruction. However, this poset is not
a least obstruction for either covering property.
Indeed, any map $f\colon (2^\omega,=)\to P$
preserving finite incompatibility satisfies
\[
 x\ne y\quad\Longrightarrow\quad f(x)\perp f(y).
\]
Here $p\perp q$ means that $p$ and $q$ have no common extension.
Yet Todor\v{c}evi\'c constructed a Borel poset with no countable
$2$-linked cover in which every family of pairwise incompatible
conditions is countable~\cite[Claims~1 and~2]{T1991}
(see also~\cite{JRS1994}).

For countable Borel $n$-linked covers, a natural candidate
for a least obstruction is the Borel poset $\mathbb P_n$
constructed by Xiao~\cite{X2023}.
Xiao~\cite[Question~1]{X2023} asked whether every Borel
poset $P$ with no countable Borel $2$-linked cover admits
a Borel map from $\mathbb P_2$ to $P$ preserving
incompatible pairs.
We give a negative answer in
Example~\resultref{ex:nonborel-incompatibility}.
However, if binary compatibility in $P$ is Borel,
we obtain a positive answer, and the witnessing map
can even be chosen to be a continuous injection.
Here, for $2\leq n<\omega$, we say that a Borel poset $P$
has \emph{Borel $n$-ary compatibility} if the set
\[
 \bigl\{\langle p_i:i<n\rangle\in P^n:
 \exists q\in P\ \forall i<n\ (q\leq p_i)\bigr\}
\]
is Borel.
More generally, we prove the following dichotomy
for every $2\leq n<\omega$.

\begin{mainthm}[Theorem~\resultref{thm:injective-dichotomies}\textup{(a)}]\label{thm:main-linked}
Fix $2\leq n<\omega$. For every Borel poset $P$ with Borel $n$-ary
compatibility, exactly one of the following holds.
\begin{enumerate}[label=\textup{(\roman*)},nosep]
\item $P$ has a countable cover by Borel $n$-linked sets.
\item There is a continuous injection $\Phi\colon\mathbb P_n\to P$
      that preserves finite incompatibility.
\end{enumerate}
\end{mainthm}

A centered cover requires the same pieces to be $n$-linked for every
$2\leq n<\omega$. The Borel poset $\mathbb P_\ast$ is a countable union
of centered sets and has a countable Borel $n$-linked cover for each
such $n$, but it has no countable Borel centered
cover~\cite[Theorems~5 and~6]{X2023}.

\begin{mainthm}[Theorem~\resultref{thm:injective-dichotomies}\textup{(b)}]\label{thm:main-centered}
For every Borel poset $P$ with Borel compatibility in every finite
arity, exactly one of the following holds.
\begin{enumerate}[label=\textup{(\roman*)},nosep]
\item $P$ has a countable cover by Borel centered sets.
\item There is a continuous injection $\Phi\colon\mathbb P_\ast\to P$
      that preserves finite incompatibility.
\end{enumerate}
\end{mainthm}

Thus, under the respective Borel compatibility assumptions,
$\mathbb P_n$ and $\mathbb P_\ast$ are least obstructions
for the two covering properties in Question~1.

Our third theorem shows that among Borel posets with
no perfect centered subset, $(2^\omega,=)$ is a least
obstruction for both covering properties.

\begin{mainthm}[Corollary~\resultref{cor:perfect-centered}]\label{thm:main-perfect-set}
A Borel poset has no perfect set of pairwise incompatible elements
if and only if every perfect subset contains a perfect centered subset.
\end{mainthm}

The proofs of Theorems~\resultref{thm:main-linked}
and~\resultref{thm:main-centered} begin with the
$\mathcal G_0$ dichotomy and its
extensions~\cite{KST1999,L2009,LZ2020}.
The difficulty is to pass from the resulting hypergraph
homomorphisms to continuous injections preserving finite
incompatibility. Indeed, a homomorphism into an
incompatibility hypergraph need not send finite
independent sets to centered sets.

The key to both proofs is the following consequence of
Theorem~\resultref{thm:main-perfect-set}
(Proposition~\resultref{prop:compatible-parameters}).
Suppose that $P$ contains no perfect set of pairwise
incompatible conditions.
Then for every nonempty perfect Polish space $X$,
every Borel map $f\colon X\to P$, and every $k\geq2$,
the set
\[
 \bigl\{\langle x_i:i<k\rangle\in X^k:
 \exists p\in P\ \forall i<k\ (p\leq f(x_i))\bigr\}
\]
is nonmeager in $X^k$.
By the Jankov--von Neumann uniformization theorem,
we can therefore choose common lower bounds continuously
on a nonmeager $G_\delta$ subset of $X^k$.

The paper is organized as follows.
In Section~\ref{sec:perfect-sets}, we prove
Theorem~\resultref{thm:main-perfect-set}.
In Sections~\ref{sec:finite-dimensional}
and~\ref{sec:centered}, we prove
Theorems~\resultref{thm:main-linked}
and~\resultref{thm:main-centered}, respectively,
without requiring $\Phi$ to be injective.
Section~\ref{sec:finite-dimensional} also shows that
the assumption of Borel $n$-ary compatibility in
Theorem~\resultref{thm:main-linked} cannot be omitted.
In Section~\ref{sec:injective}, we show that $\Phi$
can be chosen to be injective in both theorems.

\section{Preliminaries}\label{sec:preliminaries}

For a standard Borel space with no specified topology,
we fix a Polish topology generating its Borel sets.
A perfect set
is a nonempty closed set with no isolated points. A Cantor set is a
subspace homeomorphic to $2^\omega$.

\subsection{Borel posets and compatibility}\label{subsec:posets}

All posets are nonempty. For a poset $P$ and $p\in P$, write
\[
\mathord\downarrow p=\{q\in P:q\leq p\}.
\]

\begin{definition}\label{def:poset-compatibility}
Let $P$ be a poset and $A\subseteq P$.
\begin{itemize}[nosep]
\item $A$ is \emph{$n$-linked} if every subset of $A$ of size at most
$n$ has a common lower bound in $P$, where $1\leq n<\omega$;
\item $A$ is \emph{centered} if every finite subset of $A$ has a common
lower bound in $P$.
In particular, a finite subset of $P$ is centered
if and only if it has a common lower bound in $P$.
\item Two conditions $p,q\in P$ are \emph{compatible} if they have a
common lower bound, and \emph{incompatible} otherwise. In the latter
case, we write $p\perp q$.
\item $P$ satisfies the \emph{countable chain condition} (ccc) if every
set of pairwise incompatible conditions is countable.
\item $P$ has \emph{precalibre $\aleph_1$} if every uncountable subset
of $P$ contains an uncountable centered subset.
\end{itemize}
We say that $P$ is \emph{$\sigma$-$n$-linked} or \emph{$\sigma$-centered}
if it is a countable union of $n$-linked or centered sets, respectively.

Let $Q$ be a poset. A map $f\colon Q\to P$
\emph{preserves finite incompatibility} if,
for every finite $a\subseteq Q$ with no common lower bound in $Q$,
the set $f[a]$ has no common lower bound in $P$.
\end{definition}

For the Borel versions of the ccc and precalibre $\aleph_1$ we test
the corresponding properties on perfect sets.

\begin{definition}\label{def:borel-poset}
A \emph{Borel poset} is a standard Borel space $P$ with a Borel partial order.
\begin{itemize}[nosep]
\item $P$ is \emph{Borel $\sigma$-$n$-linked} or \emph{Borel
$\sigma$-centered} if it has a countable cover by Borel $n$-linked or
Borel centered sets, respectively.
\item $P$ satisfies the \emph{Borel ccc} if it has no perfect set of
pairwise incompatible conditions.
\item $P$ has \emph{Borel precalibre} if every perfect subset of $P$
contains a perfect centered subset.
\end{itemize}
\end{definition}

\subsection{Hypergraphs}\label{subsec:hypergraphs}

Let $X$ be a Polish space. We use the
sum topology on $\bigsqcup_{n\geq2}X^n$ where each $X^n$ is clopen
and carries its product topology. Regard an $n$-tuple in $X$ as a function on $n$,
so that tuples of different lengths belong to disjoint clopen  subspaces. 

\begin{definition}\label{def:tuple-hypergraphs}
For $2\leq n<\omega$, an \emph{$n$-dimensional hypergraph} on $X$ is a
set $\mathcal{H}\subseteq X^n$ of nonconstant tuples, invariant under coordinate
permutations. 
A \emph{finitary hypergraph} on $X$ is a set
$\mathcal{H}\subseteq\bigsqcup_{n\geq2}X^n$ such that $\mathcal{H}\cap X^n$ is an
$n$-dimensional hypergraph for every $n\geq2$.
\end{definition}

Henceforth, by a hypergraph we mean a finitary hypergraph.
For hypergraphs $\mathcal{H}$ on $X$ and $\mathcal{K}$ on $Y$, a \emph{homomorphism}
from $\mathcal{H}$ to $\mathcal{K}$ is a map $f\colon X\to Y$ such that for each $n\geq2$
and each edge $\langle x_i:i<n\rangle\in \mathcal{H}$, the tuple $\langle f(x_i):i<n\rangle$ belongs to $\mathcal{K}$. 

For a tuple $e=\langle x_i:i<n\rangle$, write $\operatorname{ran}(e)=\{x_i:i<n\}$.
A set $A\subseteq X$ contains an edge $e$ if $\operatorname{ran}(e)\subseteq A$.
A set $A\subseteq X$ is \emph{independent} for a hypergraph $\mathcal{H}$ if it
contains no edge of $\mathcal{H}$. 

A countable Borel coloring of $\mathcal{H}$ is a
Borel map $c\colon X\to\omega$ such that
$c^{-1}[\{m\}]$ is independent for every $m\in\omega$.

Fix a sequence $\langle t_j:j\in\omega\rangle$ such that
$t_j\in\omega^j$ for every $j\in\omega$ and every
$s\in\omega^{<\omega}$ is an initial segment of some $t_j$.

For $a\in\{2,3,\ldots\}^\omega$, let
\[
 Y_a=\prod_{j\in\omega}a(j)
 \qquad\text{and}\qquad
 T_a(d)=\prod_{j<d}a(j).
\]
We equip $Y_a$ with the product topology.
For $s\in T_a(d)$, put
$N_s=\{x\in Y_a:s\subseteq x\}$.

For each $j\in\omega$, define $t_j^a\in T_a(j)$ by
\[
 t_j^a(i)=\min\{t_j(i),a(i)-1\}
 \qquad(i<j).
\]
Then every $s\in T_a(d)$ is an initial segment
of some $t_j^a$.

\begin{definition}\label{def:finite-g0}
The hypergraph $\mathcal{G}_a\subseteq\bigcup_{j\in\omega}Y_a^{a(j)}$ consists of
the tuples
\[
 \langle t_j^a{}^\frown d{}^\frown y:d<a(j)\rangle
\]
and their coordinate permutations where $j\in\omega,\ y\in\prod_{i>j}a(i)$.

For each \(n\geq 2\), let \(a_n\equiv n\) be the constant sequence and set
\(n^\omega=Y_n=Y_{a_n}\), \(\mathcal{G}_n=\mathcal{G}_{a_n}\subseteq (n^\omega)^n\).
Let \(a_\ast(j)=j+2\) for \(j\in\omega\), set
\(Y_\ast=Y_{a_\ast}\), \(\mathcal{G}_\ast=\mathcal{G}_{a_\ast}\).

\end{definition}

\subsection{Posets and hypergraphs}\label{subsec:posets-and-hypergraphs}

We next describe countable Borel covers of posets by
$n$-linked or centered sets in terms of Borel
colorings of hypergraphs.

\subsubsection{Incompatibility hypergraphs}\label{subsec:incompatibility-hypergraphs}

For a poset $P$ and $2\leq n<\omega$, let
$\perp_P^n\subseteq P^n$ consist of the \emph{incompatible} tuples,
those whose ranges are not centered in $P$. Put $\perp_P^{<\omega}=\bigsqcup_{n\geq2}\perp_P^n$.
We write $\perp_n$ and $\perp_{<\omega}$ when $P$ is clear.
The independent sets of $\perp_n$ are exactly the $n$-linked sets,
and the independent sets of $\perp_{<\omega}$ are exactly the
centered sets.

In general, if $P$ is Borel, then $\perp_P^n$ is coanalytic, since its complement
is the projection of the Borel relation $q\leq p_i$ for all $i<n$.

We say that $P$ has \emph{Borel $n$-ary compatibility} if $\perp_P^n$
is Borel, and \emph{Borel finite compatibility relations} if $\perp_P^{<\omega}$ is Borel. Repeating entries shows that Borel $n$-ary
compatibility implies Borel $m$-ary compatibility for $2\leq m\leq n$.

A map $\Phi\colon Q\to P$ preserves finite
incompatibility if and only if it is a homomorphism
from $\perp_Q^{<\omega}$ to $\perp_P^{<\omega}$.

\subsubsection{Xiao's posets}\label{subsec:xiao-posets}

For $2\leq n<\omega$, let $P_n$ be the set of nonempty finite
$\mathcal{G}_n$-independent subsets of $n^\omega$. Similarly, let $P_\ast$ be
the set of nonempty finite $\mathcal{G}_\ast$-independent subsets of $Y_\ast$.
Write $\mathbb P_n=(P_n,\supseteq)$ and $\mathbb P_\ast=(P_\ast,\supseteq)$,
as in Xiao~\cite[Definition~4]{X2023} with the empty condition omitted.

For $X\subseteq\omega^\omega$ and $k\geq1$, identify each $k$-element
subset of $X$ with its increasing lexicographic enumeration.
The topology on $[X]^k$, viewed as a subset of $X^k$, is the subspace topology.
The topologies of $P_n$ and $P_\ast$ are inherited from
$\bigsqcup_{k\geq1}[n^\omega]^k$ and
$\bigsqcup_{k\geq1}[Y_\ast]^k$, respectively.

For each $j\in\omega$, the set of edges of
$\mathcal G_a$ arising from $t_j^a$ and their coordinate
permutations is compact. Hence $\mathcal G_a$ is
$F_\sigma$.

It follows that $P_n$ and $P_\ast$ are Borel sets.
In either poset, a finite family of conditions is
centered if and only if its union is independent.
Thus compatibility is Borel in every finite arity.

The following proposition follows from the proofs of
Theorems~5(2)--(4) and~6 of Xiao~\cite{X2023},
with $a_\ast(j)=j+2$ in the variable-arity case.

\begin{proposition}\label{prop:xiao}
\begin{enumerate}[label=\textup{(\roman*)},nosep]
\item For each $2\leq n<\omega$, $\mathbb P_n$ is $\sigma$-centered
and has no countable Borel $n$-linked cover. If $n\geq3$, it has a
countable Borel $(n-1)$-linked cover.
\item $\mathbb P_\ast$ is $\sigma$-centered, has a countable Borel
$r$-linked cover for every $2\leq r<\omega$, and has no countable
Borel centered cover.
\end{enumerate}
\end{proposition}

\section{A perfect set dichotomy for Borel posets}\label{sec:perfect-sets}

Since binary compatibility in a Borel poset $P$ is analytic,
it follows from Galvin's theorem~\cite[Theorem~19.7]{K1995}
that $P$ satisfies the Borel ccc if and only if every perfect
subset of $P$ contains a perfect $2$-linked subset.
In this section we show that ``$2$-linked'' can be replaced
by ``centered'' in this characterization.

The analogue of Galvin's theorem for triples is false.
Indeed, there is a clopen coloring of $[2^\omega]^3$ with
two colors that admits no perfect homogeneous
set~\cite[Exercise~19.10]{K1995}.
For the compatibility relations of a Borel poset, however,
we have the following dichotomy.

\begin{theorem}\label{thm:perfect-centered}
Let $(2^\omega,\leq)$ be a Borel poset.
Exactly one of the following holds.
\begin{enumerate}[label=\textup{(\roman*)}]
\item There is a perfect set of pairwise incompatible elements.
\item Every perfect set contains a perfect centered subset.
\end{enumerate}
\end{theorem}

\subsection{Blass's polarized partition theorem}\label{subsec:blass-partition}

For each $n\geq2$, Blass~\cite{B1981} proved that every finite
Borel coloring of $[2^\omega]^n$ admits a perfect set
$C\subseteq2^\omega$ such that at most $(n-1)!$ colors occur
on $[C]^n$. In fact, $C$ can be chosen so that any two $n$-element
subsets of $C$ with the same pattern have the same color.
There are at most $(n-1)!$ such patterns.

We will use a polarized version of this result established
in Blass's proof. We now introduce the notation needed
to state the theorem.

\begin{definition}\label{def:skew-trees}
Let $T\subseteq 2^{<\omega}$ be a tree.
Write $[T]$ for its set of infinite branches.
\begin{itemize}[nosep]
\item A \emph{fork} is a node with both immediate successors in $T$.
A nonempty tree is \emph{perfect} if every node extends to a fork.
\item A tuple $\langle T_i:i<r\rangle$ of perfect trees is
\emph{skew} if, for every $n\in\omega$,
\[
 \left|\left\{(i,s):i<r,\ s\in 2^n,\ s^\frown 0,s^\frown 1\in T_i\right\}\right|\leq 1.
\]
\end{itemize}
\end{definition}

\begin{definition}\label{def:blass-pattern}
Fix a finite skew tuple $\langle T_i:i<r\rangle$ and a tuple $\bar n=\langle n_i:i<r\rangle$
of positive integers. For distinct $x,y\in2^\omega$, let $\Delta(x,y)$
be their longest common initial segment.
\begin{itemize}[nosep]
\item An \emph{$\bar n$-set} is a tuple $\bar a=\langle a_i:i<r\rangle$ in which
each $a_i$ is an $n_i$-element subset of $[T_i]$. The space of
$\bar n$-sets carries the product topology.
\item List the points of $a_i$ as
$a_{i,0}<_{\mathrm{lex}}\cdots<_{\mathrm{lex}}a_{i,n_i-1}$.
The \emph{pattern} of $\bar a$ is the linear order
$<_{\bar a}$ on $\{(i,j):i<r,\ 1\leq j<n_i\}$ defined by
\[
 (i,j)<_{\bar a}(i',j')
 \Longleftrightarrow
 |\Delta(a_{i,j-1},a_{i,j})|
 <
 |\Delta(a_{i',j'-1},a_{i',j'})|.
\]
\item Suppose the $[T_i]$ are pairwise disjoint. The \emph{distribution}
of a finite set $a\subseteq\bigcup_{i<r}[T_i]$ is
$\langle |a\cap[T_i]|:i<r\rangle$. For nonempty $a$, list the indices for which
$a\cap[T_i]\ne\varnothing$ as $i_0<\cdots<i_{s-1}$. The \emph{pattern}
of $a$ is the pattern of the tuple $\langle a\cap[T_{i_j}]:j<s\rangle$.
\end{itemize}
\end{definition}

\begin{theorem}[Blass {\cite[p.~274]{B1981}}]\label{thm:blass-partition}
Let $\langle T_i:i<r\rangle$ be a finite skew tuple of perfect trees and let
$\bar n=\langle n_i:i<r\rangle$ be a tuple of positive integers.
Fix a pattern $\prec$ of $\bar n$-sets. For every partition
of the space of $\bar n$-sets in $\langle T_i:i<r\rangle$ into finitely many open pieces, there are perfect
subtrees $S_i\subseteq T_i$ such that all $\bar n$-sets of pattern
$\prec$ in $\langle S_i:i<r\rangle$ lie in the same piece.
\end{theorem}

\subsection{Proof of the perfect set dichotomy}\label{subsec:perfect-set-dichotomy}

Assume that the poset satisfies the Borel ccc. To find a centered
Cantor subset of a given perfect set, we proceed by successive
binary splittings. At each stage $k\in\omega$, we obtain $2^k$
pairwise disjoint Cantor sets whose union is $2^k$-linked.

To pass from stage $k$ to stage $k+1$, we first shrink
each of the $2^k$ Cantor sets so that their union is
$2^{k+1}$-linked. We do this by applying the following
lemma successively for $n=2^k+1,\ldots,2^{k+1}$.

\begin{lemma}\label{lem:finite-compatible}
Let $(2^\omega,\leq)$ be a Borel poset satisfying the Borel ccc,
and let $1\leq r<n<\omega$. Let $K_0,\ldots,K_{r-1}$ be pairwise
disjoint Cantor sets and put $K=\bigcup_{i<r}K_i$.
Suppose that $K$ is $(n-1)$-linked and that the set
$\{a\in[K]^n:a\text{ is centered}\}$ is clopen in $[K]^n$.
Then there are Cantor sets $C_i\subseteq K_i$ for $i<r$
such that $\bigcup_{i<r}C_i$ is $n$-linked.
\end{lemma}

\begin{proof}
Applying the construction of Blass~\cite[p.~273]{B1981}
simultaneously to the trees of the $K_i$, we obtain a skew
tuple $\langle T_i:i<r\rangle$ of perfect trees such that
$[T_i]\subseteq K_i$ for every $i<r$.

Fix a distribution $\langle n_i:i<r\rangle$ of $n$ points
among the $[T_i]$. Let $I=\{i<r:n_i>0\}$ and put
$\bar n=\langle n_i:i\in I\rangle$.
We partition the space of $\bar n$-sets
$\langle a_i:i\in I\rangle$ in $\langle T_i:i\in I\rangle$
according to whether $\bigcup_{i\in I}a_i$ is centered.
Both pieces are clopen by hypothesis.

There are only finitely many possible distributions and patterns.
Applying Theorem~\resultref{thm:blass-partition} successively to each
such pair, we obtain perfect subtrees $S_i\subseteq T_i$ for $i<r$.
Put $C_i=[S_i]$. Then any two $n$-element subsets of
$\bigcup_{i<r}C_i$ with the same distribution and pattern are either
both centered or both noncentered.

Suppose that $\bigcup_{i<r}C_i$ is not $n$-linked.
Since $K$ is $(n-1)$-linked, there is an $n$-element
set $b\subseteq\bigcup_{i<r}C_i$ with no common lower bound.
Since $n>r$, some $C_i$ contains two points of $b$. Choose $i<r$ and
distinct $u,v\in b\cap C_i$ so that
\[
 |\Delta(u,v)|=\max\{|\Delta(x,y)|:j<r,\ x,y\in b\cap C_j,\ x\ne y\}.
\]
Put $t=\Delta(u,v)$, $a=b\setminus\{u,v\}$, and
$Q=\{x\in C_i:t\subseteq x\}$. This is a nonempty clopen subset of
$C_i$ and hence a Cantor set.

We claim that $a\cup\{x,y\}$ has the same distribution
and pattern as $b$ for all distinct $x,y\in Q$.
By the maximality of $|t|$, we have $b\cap Q=\{u,v\}$.
Assume $u<_{\mathrm{lex}}v$ and $x<_{\mathrm{lex}}y$.
For every $c\in a\cap C_i$, we have
\[
 \Delta(c,u)=\Delta(c,v)=\Delta(c,x)=\Delta(c,y)
 \quad\text{and}\quad
 |\Delta(c,x)|<|t|\leq|\Delta(x,y)|.
\]
Thus $x$ and $y$ occupy the same positions in the
lexicographic ordering of $(a\cap C_i)\cup\{x,y\}$
as $u$ and $v$ do in $b\cap C_i$.
By the maximality of $|t|$ and the skewness of the
trees, all other splitting lengths in the pattern
of $b$ are strictly less than $|t|$.
The equalities above show that replacing $u,v$ by
$x,y$ leaves these lengths unchanged.
Since $|\Delta(x,y)|\geq |t|$, the pattern is unchanged.
This proves the claim.

By the choice of the $C_j$, the set $a\cup\{x,y\}$
has no common lower bound for any distinct $x,y\in Q$.

Since $K$ is $(n-1)$-linked, the set $a\cup\{x\}$
has a common lower bound for every $x\in Q$.
Consider the Borel relation
\[
 R=\{(x,p)\in Q\times 2^\omega:
       p\leq q\text{ for every }q\in a\cup\{x\}\}.
\]
By the Jankov--von Neumann uniformization theorem,
$R$ admits a Baire measurable selector whose restriction
to a dense $G_\delta$ subset of $Q$ is continuous
\cite[Theorems~18.1 and~8.38]{K1995}.
Hence there are a Cantor set $D\subseteq Q$ and a
continuous map $f\colon D\to 2^\omega$ such that
$f(x)$ is a common lower bound of $a\cup\{x\}$
for every $x\in D$.

For distinct $x,y\in D$, any common lower bound of
$f(x)$ and $f(y)$ would be a common lower bound of
$a\cup\{x,y\}$. Thus $f(x)\perp f(y)$.
In particular, $f$ is injective, so $f[D]$ is a Cantor
set of pairwise incompatible conditions, contrary to
the Borel ccc.
\end{proof}

We now prove Theorem~\resultref{thm:perfect-centered}.

\begin{proof}
The two alternatives are clearly mutually exclusive.

Suppose that \textup{(i)} fails. To prove \textup{(ii)},
fix a perfect set $X\subseteq 2^\omega$. We will construct
a centered Cantor set $C\subseteq X$.

For every $1\leq n<\omega$, the set
\[
\bigl\{\langle x_i:i<n\rangle\in X^n:
\exists p\in 2^\omega\ \forall i<n\ (p\leq x_i)\bigr\}
\]
is analytic, and hence its characteristic function is Baire measurable.
By Kechris~\cite[Exercise~19.4]{K1995}, there is a Cantor
set $K_\varnothing\subseteq X$ such that, for every
$1\leq n<\omega$, the set
$\{a\in[K_\varnothing]^n:a\text{ is centered}\}$
is clopen in $[K_\varnothing]^n$.

Starting with $K_\varnothing$, we recursively construct
a family $\{K_s:s\in 2^{<\omega}\}$ of Cantor sets
satisfying the following conditions.
\begin{enumerate}[label=\textup{(\arabic*)}]
\item For every $s\in 2^{<\omega}$, $K_{s^\frown0}$ and
$K_{s^\frown1}$ are disjoint subsets of $K_s$.
\item For every $s\in 2^{<\omega}$,
$\operatorname{diam}(K_s)\leq 2^{-|s|}$.
\item For every $k\in\omega$,
$U_k=\bigcup_{s\in 2^k}K_s$ is $2^k$-linked.
\end{enumerate}

Suppose that the family $\{K_s:s\in 2^k\}$ has been
constructed. Put $r=2^k$.
Since $U_k$ is $r$-linked, we may apply
Lemma~\lemref{lem:finite-compatible} successively
for $n=r+1,\ldots,2r$ to obtain Cantor sets
$L_s\subseteq K_s$ for $s\in 2^k$ such that
$\bigcup_{s\in 2^k}L_s$ is $2r$-linked.
The clopen condition in the lemma is satisfied at
each step by the choice of $K_\varnothing$.

For each $s\in 2^k$, choose two disjoint Cantor subsets
$K_{s^\frown0}$ and $K_{s^\frown1}$ of $L_s$,
each of diameter at most $2^{-(k+1)}$.
Since $U_{k+1}\subseteq\bigcup_{s\in 2^k}L_s$,
$U_{k+1}$ is $2^{k+1}$-linked.

Since $\{K_s:s\in 2^{<\omega}\}$ is a Cantor
scheme with vanishing diameters, $C=\bigcap_{k\in\omega}U_k$
is a Cantor subset of $X$.
For any finite $a\subseteq C$, choose $k$ with $|a|\leq 2^k$.
Since $a\subseteq U_k$ and $U_k$ is $2^k$-linked, $a$ has a common
lower bound. Thus $C$ is centered.
\end{proof}

We now obtain Theorem~\resultref{thm:main-perfect-set} for arbitrary
Borel posets.

\begin{corollary}\label{cor:perfect-centered}
A Borel poset satisfies the Borel ccc if and only if it has Borel precalibre.
\end{corollary}

\begin{proof}
Clearly Borel precalibre implies the Borel ccc.

For the converse, we may assume that $P$ is uncountable.
Since every uncountable Borel set contains a perfect
subset, we may replace ``perfect'' by ``uncountable Borel''
in the definitions of the Borel ccc and Borel precalibre.
Both properties are therefore invariant under Borel
isomorphisms of posets.
We may now transfer the order on $P$ to $2^\omega$
by a Borel isomorphism and apply
Theorem~\resultref{thm:perfect-centered}.
\end{proof}

We will use the following proposition to obtain continuous
choices of common lower bounds in
Sections~\ref{sec:finite-dimensional} and~\ref{sec:centered}.

\begin{proposition}\label{prop:compatible-parameters}
Let $P$ be a Borel poset satisfying the Borel ccc, $X$ a nonempty
perfect Polish space, and $f\colon X\to P$ a Borel map. For every
$k\geq2$, the set
\[
 \bigl\{\langle x_i:i<k\rangle\in X^k:
     \exists y\in P\ (y\leq f(x_i)\text{ for all }i<k)\bigr\}
\]
is nonmeager in $X^k$.
\end{proposition}

\begin{proof}
If this set were meager, the Kuratowski--Mycielski theorem would give
a Cantor set $K\subseteq X$ such that the images of any $k$ distinct
points of $K$ have no common lower bound~\cite[Theorem~19.1]{K1995}.
In particular, $|f^{-1}[\{p\}]\cap K|<k$ for every
$p\in P$. Hence $f[K]$ is uncountable. As an analytic set, $f[K]$ then contains a
Cantor set and hence, by Corollary~\resultref{cor:perfect-centered}, a
perfect centered set $C$. Choose $k$ points of $K$ with distinct
images in $C$. Their images have a common lower bound since $C$ is
centered, contradicting the choice of $K$.
\end{proof}

\section{The finite-dimensional dichotomies}\label{sec:finite-dimensional}

We now return to Question~1 for countable Borel covers
by $n$-linked sets, where $2\leq n<\omega$.
We begin by characterizing the posets that admit
a decomposition $P=\bigcup_{i<k}A_i$ into $n$-linked
sets for a given $1\leq k<\omega$.

\subsection{Finite covers}\label{subsec:finite-covers}

For covers by at most $k$ chains, the antichain $(k+1,=)$
is a least obstruction under maps preserving incomparability.
For covers by at most $k$ centered sets or by at most $k$
$n$-linked sets, the same antichain is a least obstruction
under maps preserving finite incompatibility.

\begin{proposition}\label{prop:rm-finite-basis}
Let $P$ be a poset, $1\leq k<\omega$, and $2\leq n<\omega$. The following are
equivalent.
\begin{enumerate}[label=\textup{(\roman*)}]
\item $P$ has no $k+1$ pairwise incompatible elements.
\item $P$ can be covered by at most $k$ centered sets.
\item $P$ can be covered by at most $k$ $n$-linked sets.
\end{enumerate}
If $P$ is a Borel poset with Borel binary compatibility, the covers in
\textup{(ii)} and \textup{(iii)} can be chosen Borel.
\end{proposition}

\begin{proof}
We have \textup{(ii)}$\Rightarrow$\textup{(iii)}$\Rightarrow$\textup{(i)}
since every centered set is $n$-linked and an $n$-linked set meets any
family of pairwise incompatible conditions in at most one point.

Assume \textup{(i)}. Choose a set $\{p_i:i<r\}$ of
pairwise incompatible conditions of maximum cardinality.
Then $r\leq k$.

We claim that $\mathord\downarrow p_i$ is centered
for every $i<r$. Indeed, if $u,v\leq p_i$ and $u\perp v$,
then
\[
 \{p_j:j<r,\ j\ne i\}\cup\{u,v\}
\]
would consist of $r+1$ pairwise incompatible conditions,
contrary to the choice of $r$.
Thus $\mathord\downarrow p_i$ is downward directed
and hence centered.

For $i<r$, put $C_i=\{x\in P:\exists q\in P\ (q\leq x\land q\leq p_i)\}$.
The $C_i$ cover $P$ by maximality of $\{p_i:i<r\}$.
To see that $C_i$ is centered, take a finite $a\subseteq C_i$
and choose $q_x\leq x,p_i$ for each $x\in a$.
Since $\mathord\downarrow p_i$ is centered, there is
$q\in P$ such that
$q\leq q_x\leq x$ for every $x\in a$.
This proves \textup{(ii)}.

If binary compatibility is Borel, then so is each $C_i$.
\end{proof}

Note that only the last step of the proof requires
binary compatibility to be Borel.
Nevertheless, this assumption cannot be omitted.
As we shall see in Example~\resultref{ex:nonborel-incompatibility},
a Borel poset that is the union of two centered sets
may have no countable cover by Borel $2$-linked sets.

\subsection{Countable Borel covers by \texorpdfstring{$n$-linked}{n-linked} sets}\label{subsec:countable-linked-covers}

Fix $2\leq n<\omega$. By Proposition~\resultref{prop:xiao},
$\mathbb P_n$ has no countable Borel $n$-linked cover.
We show that among Borel posets with Borel $n$-ary
compatibility, $\mathbb P_n$ is a least obstruction
to countable Borel covers by $n$-linked sets.
In Section~\ref{sec:injective}, we will show that
the map $\Phi$ in \textup{(ii)} of the following theorem
can be chosen to be injective.

\begin{theorem}\label{thm:finite-dimensional}
For every Borel poset $\mathbb P=(P,\leq)$ with Borel $n$-ary
compatibility, exactly one of the following holds.
\begin{enumerate}[label=\textup{(\roman*)}]
\item $\mathbb P$ is Borel $\sigma$-$n$-linked.
\item There is a continuous map $\Phi\colon P_n\to P$ that preserves
finite incompatibility.
\end{enumerate}
\end{theorem}

Suppose that \textup{(i)} of
Theorem~\resultref{thm:finite-dimensional} fails.
Then $\perp_P^n$ has no countable Borel coloring,
since its independent sets are exactly the $n$-linked
subsets of $P$.
To construct $\Phi\colon P_n\to P$ in \textup{(ii)},
we first apply the following theorem of Lecomte
to the Borel hypergraph $\perp_P^n$.

\begin{theorem*}[Lecomte {\cite[Theorem~1.4]{L2009}}]
Let $2\leq n<\omega$, and let $\mathcal{H}$ be an analytic $n$-dimensional
hypergraph on a Polish space $X$. Exactly one of the following holds.
\begin{enumerate}[label=\textup{(\alph*)}]
\item $\mathcal{H}$ admits a countable Borel coloring.
\item There is a continuous homomorphism from $\mathcal{G}_n$ to $\mathcal{H}$.
\end{enumerate}
\end{theorem*}

Thus there is a continuous homomorphism
$f\colon n^\omega\to P$ from $\mathcal G_n$
to $\perp_P^n$.
Following Xiao~\cite[proof of Theorem~9]{X2023},
we might try to define $\Phi$ on all of $P_n$ by
choosing, for each $a\in P_n$, a common lower bound
$\Phi(a)$ of $f[a]$.
Such a map $\Phi$ would preserve finite incompatibility.
Indeed, let $\mathcal A\subseteq P_n$ be a finite family
with no common lower bound in $\mathbb P_n$.
Then $\bigcup\mathcal A$ contains a $\mathcal G_n$-edge.
Since $f$ is a homomorphism, $f[\bigcup\mathcal A]$
has no common lower bound in $P$.
But any common lower bound of $\Phi[\mathcal A]$
would also be a common lower bound of
$f[\bigcup\mathcal A]$.
A continuous choice of $\Phi(a)$ would therefore give
\textup{(ii)} of Theorem~\resultref{thm:finite-dimensional}.
However, the $\mathcal G_n$-independence of $a$
does not guarantee that $f[a]$ has a common lower bound.

Suppose that $P$ satisfies the Borel ccc.
Fix $k\geq1$ and write each $a\in P_n$ of size $k$
as $\{x_0,\ldots,x_{k-1}\}$, where
$x_0<_{\mathrm{lex}}\cdots<_{\mathrm{lex}}x_{k-1}$.
Instead of choosing a common lower bound of
$\{f(x_i):i<k\}$, we will choose a common lower
bound of $\{f(\phi_i(x_i)):i<k\}$ for suitable
continuous homomorphisms $\phi_i$ from
$\mathcal G_n$ to $\mathcal G_n$.

For this purpose, we adapt the construction of Miller
and Vidny\'anszky~\cite[proof of Lemma~9]{MV2020}
in their generalization of the Harrington--Marker--Shelah
theorem.
Their argument yields the homomorphisms in the following
lemma for $n=k=2$.

\begin{lemma}\label{lem:products}
Let $\mathbb P=(P,\leq)$ be a Borel poset satisfying
the Borel ccc and let $f\colon n^\omega\to P$ be Borel.
For every $k\geq1$, there are continuous homomorphisms
$\{\phi_i:i<k\}$ from $\mathcal G_n$ to $\mathcal G_n$
and a continuous map $F\colon(n^\omega)^k\to P$
such that, for every $\langle x_i:i<k\rangle\in(n^\omega)^k$,
\[
 F(x_0,\ldots,x_{k-1})\leq f(\phi_i(x_i))
 \qquad\text{for all }i<k.
\]
\end{lemma}

\begin{proof}
Put $X=n^\omega$ and let
\[
 R=\{(\langle x_i:i<k\rangle,p)\in X^k\times P:p\leq f(x_i)\text{ for all }i<k\}.
\]
Let $A=\operatorname{proj}_{X^k}(R)$.
If $k=1$, then $A=X$.
If $k\geq2$, then $A$ is nonmeager in $X^k$
by Proposition~\resultref{prop:compatible-parameters}.
Since $R$ is Borel, $A$ is analytic and hence has
the Baire property.
Thus there is a nonempty basic open rectangle
$U\subseteq X^k$ such that $A$ contains a dense
$G_\delta$ subset $D_0$ of $U$.

By the Jankov--von Neumann uniformization theorem,
$R\cap(D_0\times P)$ admits a Baire measurable
selector whose restriction to a dense $G_\delta$
subset $D$ of $D_0$ is continuous
\cite[Theorems~18.1 and~8.38]{K1995}.
Denote this restriction by $h\colon D\to P$.

Since $D$ is a dense $G_\delta$ subset of $U$,
it is nonmeager in $X^k$.
Applying Lemma~\lemref{lem:growing-rectangles}\textup{(2)}
to $D$ with $a=b\equiv n$, we obtain continuous
homomorphisms $\{\phi_i:i<k\}$ from $\mathcal G_n$ to
$\mathcal G_n$ such that
\[
 \prod_{i<k}\phi_i[X]\subseteq D.
\]
Put $F=h\circ(\phi_0\times\cdots\times\phi_{k-1})$.
Then $F$ is continuous and, for every
\mbox{$\langle x_i:i<k\rangle\in X^k$},
\[
 F(x_0,\ldots,x_{k-1})
 \leq f(\phi_i(x_i))
 \qquad\text{for all }i<k.\qedhere
\]
\end{proof}

Combining Lecomte's dichotomy with
Lemma~\lemref{lem:products}, we obtain the following lemma.
We state this consequence separately because we use it to construct an
injective map in Section~\ref{sec:injective}.

\begin{lemma}\label{lem:finite-coordinate-map}
Let $\mathbb P=(P,\leq)$ be a Borel poset satisfying
the Borel ccc.
Suppose that $P$ has Borel $n$-ary compatibility
and is not Borel $\sigma$-$n$-linked.
For every $k\geq1$, there is a continuous map
$F\colon(n^\omega)^k\to P$ such that $F[A]$ has
no common lower bound in $P$ whenever
$A\subseteq(n^\omega)^k$ is finite and
$\{u(i):u\in A\}$ contains a $\mathcal G_n$-edge
for some $i<k$.
\end{lemma}

\begin{proof}
\emergencystretch=1em
By Lecomte's dichotomy, there is a continuous
homomorphism $f\colon n^\omega\to P$ from
$\mathcal G_n$ to $\perp_P^n$.
Fix $k\geq1$ and apply Lemma~\lemref{lem:products}
to $f$ to obtain $F$ and $\{\phi_i:i<k\}$.

Let $A\subseteq(n^\omega)^k$ be finite and suppose that,
for some $i<k$, the set $\{u(i):u\in A\}$ contains
a $\mathcal G_n$-edge $\langle x_t:t<n\rangle$.
For each $t<n$, choose $u_t\in A$ with $u_t(i)=x_t$.

Since $f\circ\phi_i$ is a homomorphism from
$\mathcal G_n$ to $\perp_P^n$, the set
$\{f(\phi_i(x_t)):t<n\}$ has no common lower bound in $P$.
If $p\in P$ were a common lower bound of $F[A]$, then
\[
 p\leq F(u_t)\leq f(\phi_i(x_t))
 \qquad\text{for every }t<n,
\]
a contradiction.
\end{proof}

We next partition $P_n$ into countably many clopen
sets so that, on each set, the map given by
Lemma~\lemref{lem:finite-coordinate-map}
preserves finite incompatibility in $\mathbb P_n$.
More precisely, if $B\subseteq[n^\omega]^k$ is one of
these sets and $\mathcal A\subseteq B$ is a finite
family with no common lower bound in $\mathbb P_n$,
then $\{c(i):c\in\mathcal A\}$ contains a $\mathcal G_n$-edge
for some $i<k$.

Since we will need the same construction for
$\mathbb P_\ast$ in Section~\ref{sec:centered},
we work with $\mathcal G_a$ for arbitrary
$a\in\{2,3,\ldots\}^\omega$.
The argument of Lecomte~\cite[Corollary~12]{L2007}
gives the following lemma for $\mathcal G_2$.

\begin{lemma}\label{lem:edge-closure}
Fix $a\in\{2,3,\ldots\}^\omega$.
For every $m\geq2$, $\mathcal G_a\cap[Y_a]^m$
is closed in $[Y_a]^m$.
\end{lemma}

\begin{proof}
Let $\langle x_i:i<m\rangle\in[Y_a]^m$ be in the
closure of $\mathcal G_a\cap[Y_a]^m$.
Choose $j\in\omega$ such that $x_0(j)\ne x_1(j)$.
Fix $\ell>j$ and choose
\[
 \langle y_i:i<m\rangle\in
 \mathcal G_a\cap[Y_a]^m\cap
 \prod_{i<m}N_{x_i\restr(\ell+1)}.
\]
Since $y_0(j)\ne y_1(j)$, by Definition~\resultref{def:finite-g0},
$j$ is the unique coordinate at which the $y_i$ differ.
In particular, $m=a(j)$.
As $y_0<_{\mathrm{lex}}\cdots<_{\mathrm{lex}}y_{m-1}$,
for every $i<m$ we have
\[
 x_i\restr j=t_j^a,\qquad
 x_i(j)=i,\qquad
 x_i(\ell)=x_0(\ell).
\]
Since $\ell>j$ was arbitrary, letting
$z=\langle x_0(\ell):\ell>j\rangle$, we obtain
\[
 x_i=t_j^a{}^\frown i{}^\frown z
 \qquad(i<m).
\]
Hence $\langle x_i:i<m\rangle\in\mathcal G_a$.
\end{proof}

For $a\in\{2,3,\ldots\}^\omega$, let $P_a$ be the
set of all nonempty finite $\mathcal G_a$-independent
subsets of $Y_a$, and put $\mathbb P_a=(P_a,\supseteq)$.
We equip $P_a$ with the subspace topology inherited
from $\bigsqcup_{k\geq1}[Y_a]^k$.
Thus $\mathbb P_{a_n}=\mathbb P_n$ and
$\mathbb P_{a_\ast}=\mathbb P_\ast$.

\begin{lemma}\label{lem:localization}
Fix $a\in\{2,3,\ldots\}^\omega$.
Then there is a partition
$P_a=\bigsqcup_{j\in\omega}B_j$ into sets clopen in $P_a$.
For each $j\in\omega$, there is a positive integer $k_j$
such that $B_j\subseteq[Y_a]^{k_j}$.
If a finite family $\mathcal A\subseteq B_j$ has no
common lower bound in $\mathbb P_a$, then
$\{c(i):c\in\mathcal A\}$ contains a $\mathcal G_a$-edge
for some $i<k_j$.
\end{lemma}

\begin{proof}
We first construct a countable clopen cover of $P_a$.
For each $c\in P_a$, put $k=|c|$ and write
$c=\{x_0,\ldots,x_{k-1}\}$, where
$x_0<_{\mathrm{lex}}\cdots<_{\mathrm{lex}}x_{k-1}$.
Choose $r\in\omega$ such that the initial segments
$x_i\restr r$, $i<k$, are pairwise distinct.

Enumerate all subsets of $k$ of size at least two as
$\langle v_t:t<N\rangle$.
In tuples and products indexed by $v_t$, we take
the indices in increasing order.

{\emergencystretch=2em
For each $t<N$, the $\mathcal G_a$-independence of $c$
implies that $\langle x_i:i\in v_t\rangle\notin\mathcal G_a$.
Hence, by \mbox{Lemma~\lemref{lem:edge-closure}}, we may choose
$d_t\geq r$ such that
\mbox{$\prod_{i\in v_t}N_{x_i\restr d_t}
\cap\mathcal G_a=\varnothing$}.\par}

Put $d=\max(\{r\}\cup\{d_t:t<N\})$ and
$s_i=x_i\restr d$ for $i<k$.
Then $U(c)=P_a\cap\prod_{i<k}N_{s_i}$ is a clopen
neighborhood of $c$ in $P_a$.

{\emergencystretch=1em
Enumerate the family $\{U(c):c\in P_a\}$ without repetitions
as $\langle U_\ell:\ell\in\omega\rangle$.
The nonempty differences \mbox{$U_\ell\setminus\bigcup_{p<\ell}U_p$}
form a clopen partition $\{B_j:j\in\omega\}$ of $P_a$,
with $B_j\subseteq[Y_a]^{k_j}$ for some $k_j\geq1$.
The partition is infinite since $P_a$ contains sets
of arbitrarily large \mbox{finite size}.\par}

We now show that each $B_j$ has the desired property.
Fix $j\in\omega$ and put $k=k_j$.
\begin{samepage}
Choose $c\in P_a\cap[Y_a]^k$ such that
$B_j\subseteq U(c)$ and retain the notation
introduced above for $c$.
\end{samepage}

Let $\mathcal A\subseteq B_j$ be finite with no
common lower bound in $\mathbb P_a$.
Then $\bigcup\mathcal A$
contains a $\mathcal G_a$-edge
$e=\langle y_h:h<m\rangle$, where
$y_0<_{\mathrm{lex}}\cdots<_{\mathrm{lex}}y_{m-1}$.

\begin{samepage}
Since $\mathcal A\subseteq U(c)$, we have
$\{y_h\restr d:h<m\}\subseteq\{s_i:i<k\}$.
We claim that $y_0\restr d=\cdots=y_{m-1}\restr d$.
Otherwise, by Definition~\resultref{def:finite-g0},
these initial segments are pairwise distinct.
Hence there are $i_0<\cdots<i_{m-1}<k$ such that
$y_h\restr d=s_{i_h}$ for every $h<m$.

Choose $t<N$ such that $v_t=\{i_h:h<m\}$.
Since $d\geq d_t$, we have
$e\in\prod_{i\in v_t}N_{x_i\restr d_t}$,
contrary to the choice of $d_t$.

Thus there is an $i<k$ such that $y_h\restr d=s_i$
for every $h<m$. Hence
\[
 \operatorname{ran}(e)\subseteq
 N_{s_i}\cap\bigcup\mathcal A
 =\{b(i):b\in\mathcal A\}.\qedhere
\]
\end{samepage}
\end{proof}

Let $P_n=\bigsqcup_{j\in\omega}B_j$ be the partition
given by Lemma~\lemref{lem:localization} with $a=a_n$.
We seek pairwise incompatible conditions
$\{q_j\in P:j\in\omega\}$ such that no
$\mathord\downarrow q_j$ is Borel $\sigma$-$n$-linked.
We can then apply Lemma~\lemref{lem:finite-coordinate-map}
in $\mathord\downarrow q_j$ to define $\Phi$ on $B_j$.
We first find two such conditions.

\begin{lemma}\label{lem:cones}
Let $\mathbb P=(P,\leq)$ be a Borel poset satisfying
the Borel ccc.
Suppose that $P$ has Borel $n$-ary compatibility
and is not Borel $\sigma$-$n$-linked.
Then there are $p_0,p_1\in P$ with $p_0\perp p_1$
such that neither $\mathord\downarrow p_0$ nor
$\mathord\downarrow p_1$ is Borel $\sigma$-$n$-linked.
\end{lemma}

\begin{proof}
Put $X=n^\omega$ and apply Lecomte's dichotomy
to obtain a continuous homomorphism $h\colon X\to P$
from $\mathcal G_n$ to $\perp_P^n$.
By Lemma~\lemref{lem:products} with $k=2$, there are
continuous homomorphisms $\phi_0,\phi_1$ from
$\mathcal G_n$ to $\mathcal G_n$ and a continuous
map $F\colon X^2\to P$ such that
$F(y,x)\leq h(\phi_0(y)),h(\phi_1(x))$ for all $y,x\in X$.
Fix an edge $\langle x_i:i<n\rangle\in\mathcal G_n$
and put $a_i=h(\phi_0(x_i))$ for $i<n$.

Let $j$ be the largest $k\leq n$ for which some continuous
homomorphism $v$ from $\mathcal{G}_n$ to $\perp_P^n$ satisfies
$v[X]\subseteq\bigcap_{i<k}\mathord\downarrow a_i$.
Since $F(x_0,x)\leq a_0,h(\phi_1(x))$ for every
$x\in X$, the map $x\mapsto F(x_0,x)$ is a continuous
homomorphism witnessing $k=1$.
On the other hand, since $h\circ\phi_0$ is a
homomorphism, $\langle a_i:i<n\rangle\in\perp_P^n$,
so $\bigcap_{i<n}\mathord\downarrow a_i=\varnothing$.
Thus $1\leq j<n$.

Fix $v$ witnessing $j$.
Applying Lemma~\lemref{lem:products} to $v$ with $k=2$,
we obtain continuous homomorphisms $\psi_0,\psi_1$
from $\mathcal G_n$ to $\mathcal G_n$ and a continuous
map $H\colon X^2\to P$ such that
$H(y,x)\leq v(\psi_0(y)),v(\psi_1(x))$ for all $y,x\in X$.

We claim that $v(\psi_0(y))\perp a_j$ for some $y\in X$.
Suppose otherwise.
By Kechris~\cite[Theorems~18.1 and~8.38]{K1995},
there are a dense $G_\delta$ set $D\subseteq X$
and a continuous map $u\colon D\to P$ such that
$u(y)\leq v(\psi_0(y)),a_j$ for every $y\in D$.
Applying Lemma~\lemref{lem:growing-rectangles}\textup{(2)}
with $a=b\equiv n$, $k=1$ and $R=D$, we obtain a
continuous homomorphism $\theta$ from $\mathcal G_n$
to $\mathcal G_n$ such that $\theta[X]\subseteq D$.
Since
$u(\theta(x))\leq v(\psi_0(\theta(x)))$ for every $x\in X$,
$u\circ\theta$ is a continuous homomorphism from
$\mathcal G_n$ to $\perp_P^n$.
But
$(u\circ\theta)[X]\subseteq\bigcap_{i\leq j}\mathord\downarrow a_i$,
contrary to the maximality of $j$.

Fix such a $y$ and put $p_0=v(\psi_0(y))$ and $p_1=a_j$.
Since
\[
 H(y,x)\leq p_0,v(\psi_1(x))
 \quad\text{and}\quad
 F(x_j,x)\leq p_1,h(\phi_1(x))
\]
for every $x\in X$, the maps $H(y,\cdot)$ and
$F(x_j,\cdot)$ are continuous homomorphisms from
$\mathcal G_n$ to $\perp_P^n$ with ranges contained
in $\mathord\downarrow p_0$ and $\mathord\downarrow p_1$,
respectively.
A countable Borel $n$-linked cover of either set would
yield a countable Borel coloring of $\mathcal G_n$,
which is impossible.
\end{proof}

\begin{corollary}\label{cor:countably-many-cones}
Let $\mathbb P=(P,\leq)$ be a Borel poset satisfying
the Borel ccc.
Suppose that $P$ has Borel $n$-ary compatibility
and is not Borel $\sigma$-$n$-linked.
Then there are pairwise incompatible conditions
$\{q_j\in P:j\in\omega\}$ such that no
$\mathord\downarrow q_j$ is Borel $\sigma$-$n$-linked.
\end{corollary}

\begin{proof}
For every $r\in P$, the set $\mathord\downarrow r$
is Borel and downward closed, so it inherits the
Borel ccc and Borel $n$-ary compatibility.

We recursively choose $q_j,r_j\in P$ such that
$q_j\perp r_j$ and neither $\mathord\downarrow q_j$
nor $\mathord\downarrow r_j$ is Borel
$\sigma$-$n$-linked.
Apply Lemma~\lemref{lem:cones} to $P$ to obtain
$q_0,r_0$.
Given $r_j$, apply the lemma to $\mathord\downarrow r_j$
to obtain $q_{j+1},r_{j+1}\leq r_j$.

For $i<j$, we have $q_j\leq r_{j-1}\leq r_i$
and $r_i\perp q_i$, so $q_j\perp q_i$.
\end{proof}

We can now prove Theorem~\resultref{thm:finite-dimensional}.

\begin{proof}
The two alternatives are clearly mutually exclusive.
Indeed, if $\{A_m:m\in\omega\}$ and $\Phi$ witnessed
\textup{(i)} and \textup{(ii)}, respectively, then
$\{\Phi^{-1}[A_m]:m\in\omega\}$ would be a countable
Borel $n$-linked cover of $\mathbb P_n$, contrary to
Proposition~\resultref{prop:xiao}\textup{(i)}.

Suppose that \textup{(i)} fails.
To prove \textup{(ii)}, we construct a continuous map
$\Phi\colon P_n\to P$ preserving finite incompatibility.

If $P$ fails the Borel ccc, choose a Cantor set
$K\subseteq P$ of pairwise incompatible conditions.
Since $P_n$ has a countable clopen base, there is
a continuous injection $\Phi\colon P_n\to K$.
For distinct $a,b\in P_n$, we have
$\Phi(a)\perp\Phi(b)$.
Thus $\Phi$ preserves finite incompatibility.

We may therefore assume that $P$ satisfies the Borel ccc.
Let $P_n=\bigsqcup_{j\in\omega}B_j$ be the clopen
partition given by Lemma~\lemref{lem:localization}
with $a=a_n$, where $B_j\subseteq[n^\omega]^{k_j}$.
By Corollary~\resultref{cor:countably-many-cones},
choose pairwise incompatible conditions
$\{q_j\in P:j\in\omega\}$ such that no
$\mathord\downarrow q_j$ is Borel $\sigma$-$n$-linked.

For each $j\in\omega$, apply Lemma~\lemref{lem:finite-coordinate-map}
to $\mathord\downarrow q_j$ with $k=k_j$ to obtain a continuous
map $F_j\colon(n^\omega)^{k_j}\to\mathord\downarrow q_j$.
Define $\Phi\colon P_n\to P$ by setting
$\Phi(c)=F_j(c)$ for $c\in B_j$.
Since the $B_j$ form a clopen partition of $P_n$,
$\Phi$ is continuous.

We now verify that $\Phi$ preserves finite incompatibility.
Let $\mathcal A\subseteq P_n$ be a finite family
with no common lower bound in $\mathbb P_n$.

Suppose first that $\mathcal A\subseteq B_j$ for some
$j\in\omega$.
By Lemma~\lemref{lem:localization}, the set
$\{c(i):c\in\mathcal A\}$ contains a $\mathcal G_n$-edge
for some $i<k_j$.
By the choice of $F_j$, $\Phi[\mathcal A]=F_j[\mathcal A]$
has no common lower bound in $\mathord\downarrow q_j$.
Since $\mathord\downarrow q_j$ is downward closed,
$\Phi[\mathcal A]$ has no common lower bound in $P$.

Otherwise, choose $c\in\mathcal A\cap B_j$ and
$d\in\mathcal A\cap B_\ell$ with $j\ne\ell$.
Since $\Phi(c)\leq q_j$, $\Phi(d)\leq q_\ell$
and $q_j\perp q_\ell$, we have $\Phi(c)\perp\Phi(d)$.
Thus $\Phi[\mathcal A]$ has no common lower bound in $P$.
\end{proof}

\subsection{A counterexample without Borel binary compatibility}

The following example shows that the assumption of
Borel $n$-ary compatibility in
Theorem~\resultref{thm:finite-dimensional}
is necessary for every $2\leq n<\omega$.
For $n=2$, it also gives a negative answer to
Xiao's question~\cite[Question~1]{X2023}.

\begin{example}\label{ex:nonborel-incompatibility}
There is a Borel poset $\mathbb P=(P,\leq)$ that
can be covered by two centered sets but has no
countable Borel $2$-linked cover.
Moreover, for every $2\leq n<\omega$, no map
$\Phi\colon P_n\to P$ preserves incompatible pairs.
\end{example}

\begin{proof}
Let $X=2^\omega$ and choose disjoint coanalytic sets $U_0,U_1\subseteq X$
that cannot be separated by a Borel set~\cite[Exercise~35.2]{K1995}.
For $i<2$, take a Borel relation $R_i\subseteq X^2$ whose first
projection is $X\setminus U_i$.
Put $P=X\sqcup(2\times[X]^{<\omega})$.
For $x,x'\in X$, $i<2$ and $a,b\in[X]^{<\omega}$,
define the order on $P$ by
\[
 \begin{aligned}
 x\leq x'&\quad\Longleftrightarrow\quad x=x',\\
 (i,a)\leq(i,b)&\quad\Longleftrightarrow\quad
 b\subseteq a,\\
 (i,a)\leq x&\quad\Longleftrightarrow\quad
 (x,y)\in R_i\text{ for some }y\in a.
 \end{aligned}
\]
Clearly, $\mathbb P=(P,\leq)$ is a Borel poset.

For $i<2$, put
$C_i=(X\setminus U_i)\sqcup(\{i\}\times[X]^{<\omega})$.
Since $U_0\cap U_1=\varnothing$, we have
$P=C_0\cup C_1$.

We show that each $C_i$ is centered.
Fix $i<2$ and a finite set $F\subseteq C_i$.
For each $x\in F\cap X$, choose $y_x\in X$
such that $(x,y_x)\in R_i$. Put
\[
 b=\bigcup\{a:(i,a)\in F\}\cup\{y_x:x\in F\cap X\}.
\]
Then $(i,b)$ is a common lower bound of $F$.
Thus $P$ is the union of two centered sets.

We now show that $P$ is not Borel $\sigma$-$2$-linked.
Suppose that $P=\bigcup_{j\in\omega}B_j$, where each
$B_j$ is Borel and $2$-linked.
If $x_0\in U_0$ and $x_1\in U_1$, then $x_0\perp x_1$.
Indeed, any common lower bound would be of the form
$(i,a)$ for some $i<2$, but $(i,a)\leq x_i$ would
imply $x_i\notin U_i$.
Thus no $B_j$ meets both $U_0$ and $U_1$.
Hence the Borel set
$X\cap\bigcup\{B_j:B_j\cap U_0\ne\varnothing\}$
separates $U_0$ from $U_1$, a contradiction.

Finally, fix $2\leq n<\omega$.
We show that no map $\Phi\colon P_n\to P$ preserves
incompatible pairs.

Since $P=C_0\cup C_1$ and both $C_0$ and $C_1$
are centered, $P$ has no three pairwise incompatible
conditions.
It therefore suffices to show that $\mathbb P_n$
contains three such conditions.

By Proposition~\resultref{prop:xiao}\textup{(i)},
$\mathbb P_n$ has no countable Borel $n$-linked cover.
Since $\mathbb P_n$ has Borel binary compatibility,
Proposition~\resultref{prop:rm-finite-basis} with $k=2$
implies that $\mathbb P_n$ contains three pairwise
incompatible conditions.
\end{proof}

\section{The centered dichotomy}\label{sec:centered}

We now turn to Question~1 for countable Borel covers
by centered sets.
We begin by proving an analogue of the $\mathcal G_0$
dichotomy for the incompatibility hypergraph
$\perp_P^{<\omega}$ of a Borel poset $P$ with Borel
compatibility in every finite arity.

\subsection{A dichotomy for incompatibility hypergraphs}\label{subsec:centered-vertex}

Larson and Zapletal obtained a basis under continuous
homomorphisms for the class of analytic finitary
hypergraphs of uncountable Borel chromatic number.
Applying their theorem to the hypergraph on $P$
whose edges are the finite subsets of $P$ with
no common lower bound yields the following dichotomy.

\begin{theorem*}[Larson and Zapletal {\cite[Fact~11.1.8]{LZ2020}}]
Let $\mathbb P=(P,\leq)$ be a Borel poset with Borel finite
compatibility relations. Exactly one of the following holds.
\begin{enumerate}[label=\textup{(\alph*)}]
\item $\mathbb P$ is Borel $\sigma$-centered.
\item For some $a\in\{2,3,\ldots\}^\omega$, there is
a continuous homomorphism from $\mathcal G_a$ to
$\perp_P^{<\omega}$.
\end{enumerate}
\end{theorem*}

The sequence $a$ in \textup{(b)} may depend on $P$.
We show that in \textup{(b)} the uncountable family
$\{\mathcal G_a:a\in\{2,3,\ldots\}^\omega\}$
can be replaced by the countable family
$\{\mathcal G_\ast^{\geq d}:d\in\omega\}$.

For an edge $e\in\mathcal G_a$, the
\emph{splitting level} of $e$ is the unique
coordinate at which its vertices differ.
For each $d\in\omega$, let $\mathcal G_a^{\geq d}$
consist of all edges of $\mathcal G_a$ whose
splitting level is at least $d$.

\begin{theorem}\label{thm:centered-vertex}
Let $\mathbb P=(P,\leq)$ be a Borel poset with Borel finite
compatibility relations. Exactly one of the following holds.
\begin{enumerate}[label=\textup{(\roman*)}]
\item $\mathbb P$ is Borel $\sigma$-centered.
\item For some $d\in\omega$, there is a continuous
homomorphism $f\colon Y_\ast\to P$ from
$\mathcal G_\ast^{\geq d}$ to $\perp_P^{<\omega}$.
\end{enumerate}
\end{theorem}

To deduce \textup{(ii)} of
Theorem~\resultref{thm:centered-vertex}
from \textup{(b)} above, it suffices to find,
for each $b\in\{2,3,\ldots\}^\omega$,
some $d\in\omega$ and a continuous map
$\theta\colon Y_\ast\to Y_b$ such that
$\theta[\operatorname{ran}(e)]$ contains
a $\mathcal G_b$-edge for every
$e\in\mathcal G_\ast^{\geq d}$.

For a hypergraph $\mathcal H$ on $Z$, let
$\mathcal H^\uparrow$ consist of all tuples
$e\in\bigsqcup_{m\geq2}Z^m$ such that
$\operatorname{ran}(e)$ contains an edge of $\mathcal H$.

The case $k=1$ of the following lemma yields
the desired continuous homomorphism $\theta$
from $\mathcal G_\ast^{\geq d}$ to
$\mathcal G_b^\uparrow$ for some $d\in\omega$.
In the proofs of Lemmas~\lemref{lem:centered-products}
and~\lemref{lem:injective-products}, however,
we need to choose $k$ homomorphisms so that the
product of their ranges lies in a prescribed
nonmeager set.

\begin{lemma}\label{lem:growing-rectangles}
Let $a,b\in\{2,3,\ldots\}^\omega$ be such that $a$ is
nondecreasing and $\sup_m a(m)\geq\sup_m b(m)$.
Fix $1\leq k<\omega$ and let $R\subseteq Y_b^k$ be
a nonmeager set with the Baire property.
Then for some $d\in\omega$ there are continuous
homomorphisms $\{\theta_i:i<k\}$ from
$\mathcal G_a^{\geq d}$ to $\mathcal G_b^\uparrow$
such that
$\prod_{i<k}\theta_i[Y_a]\subseteq R$.
\begin{enumerate}[label=\textup{(\arabic*)},nosep]
\item If $a=b$ and $R$ is comeager in $Y_b^k$,
we may take $d=0$.
\item If $a=b\equiv n$, we may take $d=0$, in which case
each $\theta_i$ is a homomorphism from
$\mathcal G_n$ to $\mathcal G_n$.
\end{enumerate}
\end{lemma}

\begin{proof}
Choose $\ell_0\in\omega$ and $p_i\in T_b(\ell_0)$
for $i<k$ such that $R$ is comeager in
$U=\prod_{i<k}N_{p_i}$.
Choose a family $\{O_j:j\in\omega\}$ of dense
open subsets of $U$ such that
$\bigcap_{j\in\omega}O_j\subseteq R$.

By recursion on $j\in\omega$, we choose natural
numbers $d_j$ and $\ell_j$ and a family
$\{\theta_i^j:i<k\}$ of maps from
$T_a(d_j)$ to $T_b(\ell_j)$.
We require that $d_j<d_{j+1}$,
$\ell_j<\ell_{j+1}$, and the following conditions
hold for every $j\in\omega$.
\begin{enumerate}[label=\textup{(\roman*)}]
\item For each $i<k$ and each $u\in\prod_{d_j\leq r<d_{j+1}}a(r)$,
there is a $v\in\prod_{\ell_j\leq r<\ell_{j+1}}b(r)$ such that
$\theta_i^{j+1}(s^\frown u)=\theta_i^j(s)^\frown v$ for all $s\in T_a(d_j)$.
\item For every
$\langle s_i:i<k\rangle\in T_a(d_{j+1})^k$,
$\prod_{i<k}N_{\theta_i^{j+1}(s_i)}\subseteq O_j$.
\item If $\langle x_c:c<a(m)\rangle$ is a
$\mathcal G_a$-edge with splitting level
$m\in[d_j,d_{j+1})$, then for each $i<k$
there are $q\in[\ell_j,\ell_{j+1})$ and
$v\in\prod_{q<r<\ell_{j+1}}b(r)$ such that
\[
 \{t_q^b{}^\frown e{}^\frown v:e<b(q)\}
 \subseteq
 \{\theta_i^{j+1}(x_c\restr d_{j+1}):c<a(m)\}.
\]
\end{enumerate}
The desired maps are given by
$\theta_i(x)=\bigcup_j\theta_i^j(x\restr d_j)$
for $x\in Y_a$ and $i<k$.

To choose the splitting level $q$ in \textup{(iii)},
let $\rho(s)=\min\{q:s\subseteq t_q^b\}$ for
$s\in\bigcup_{\ell\in\omega}T_b(\ell)$.
For each $\ell\in\omega$, set
$h(\ell)=1+\max_{s\in T_b(\ell)}\rho(s)$ and put
\[
 B(\ell)=\prod_{\ell\leq r<h(\ell)}b(r),
 \qquad M(\ell)=\min\bigl\{|B(\ell)|,\sup_m a(m)\bigr\}.
\]
For each $\ell$, $M(\ell)$ is finite and $a(d)\geq M(\ell)$ for all
sufficiently large $d$, since $a$ is nondecreasing and integer-valued.

Let $d_0$ be the least $d\in\omega$ such that
$a(d)\geq M(\ell_0)$.
Set $\theta_i^0(s)=p_i$ for all $i<k$
and $s\in T_a(d_0)$.

Suppose that $d_j$, $\ell_j$, and the maps
$\theta_i^j$ have been constructed, with
$a(d_j)\geq M(\ell_j)$ and
$p_i\subseteq\theta_i^j(s)$ for all $i<k$
and $s\in T_a(d_j)$.
Put $h_j=h(\ell_j)$.
To ensure \textup{(ii)}, we first choose
$\ell_{j+1}\geq h_j$ and
$w_i\in\prod_{h_j\leq r<\ell_{j+1}}b(r)$
for $i<k$ such that
\[
 \prod_{i<k}N_{s_i^\frown w_i}\subseteq O_j
\]
whenever $s_i\in T_b(h_j)$ and $p_i\subseteq s_i$
for every $i<k$.

To see that such a choice is possible,
enumerate all tuples
$\langle s_i:i<k\rangle\in T_b(h_j)^k$
with $p_i\subseteq s_i$ for every $i<k$.
There are only finitely many such tuples.

Starting with $w_i=\varnothing$ for every $i<k$,
consider these tuples in turn.
At each step, since $O_j$ is dense and open in $U$,
extend the $w_i$ to a common length so that
\[
 \prod_{i<k}N_{s_i^\frown w_i}\subseteq O_j
\]
for the current tuple.
Further extensions preserve all previous inclusions.
Finally, put $\ell_{j+1}=h_j+|w_0|$.

Let $d_{j+1}$ be the least $d>d_j$ such that
$a(d)\geq M(\ell_{j+1})$.
Fix $i<k$. For each $m\in[d_j,d_{j+1})$, put
$y_m=\theta_i^j(t_m^a\restr d_j)$.
We will verify \textup{(iii)} with
$q=q_m=\rho(y_m)$.
Since $y_m\subseteq t_{q_m}^b$ and $\ell_j\leq q_m<h_j$,
for each $e<b(q_m)$ there is a unique $v^i_{m,e}\in B(\ell_j)$ such that
\[
 y_m{}^\frown v^i_{m,e}
   =t_{q_m}^b{}^\frown e{}^\frown 0^{h_j-q_m-1}.
\]
Let $V_i=\{v^i_{m,e}:m\in[d_j,d_{j+1}),\ e<b(q_m)\}$.

We claim that $|V_i|\leq a(d_j)$.
If $|B(\ell_j)|\leq a(d_j)$, this follows from
$V_i\subseteq B(\ell_j)$.
Otherwise,
$M(\ell_j)\leq a(d_j)<|B(\ell_j)|$,
so $a(d_j)=\sup_r a(r)$.
Since $a(d_j+1)=\sup_r a(r)\geq M(\ell_{j+1})$,
the minimality of $d_{j+1}$ gives
$d_{j+1}=d_j+1$.
Consequently,
\[
 |V_i|=b(q_{d_j})\leq\sup_r b(r)\leq a(d_j).
\]

Enumerate $V_i$ without repetitions as
$\langle v_t^i:t<|V_i|\rangle$.
For each $m\in[d_j,d_{j+1})$, we want
$\theta_i^{j+1}(p)\restr[\ell_j,h_j)$ to range
over $V_i$ as $p(m)$ varies with all other
coordinates fixed.
For $p\in T_a(d_{j+1})$, set
\[
 \theta_i^{j+1}(p)
 =\theta_i^j(p\restr d_j)^\frown v_t^i{}^\frown w_i,
 \qquad
 t=\Bigl(\sum_{r\in[d_j,d_{j+1})}p(r)\Bigr)
 \bmod |V_i|.
\]

We verify \textup{(i)}--\textup{(iii)}.
If $p=s^\frown u$ as in \textup{(i)}, then
$t$ depends only on $u$.
Thus \textup{(i)} holds with
$v=v_t^i{}^\frown w_i$.

To verify \textup{(ii)}, let
$\langle s_i:i<k\rangle\in T_a(d_{j+1})^k$.
For each $i<k$, we have
$\theta_i^{j+1}(s_i)=r_i^\frown w_i$
for some $r_i\in T_b(h_j)$ extending $p_i$.
By the choice of the $w_i$,
$\prod_{i<k}N_{\theta_i^{j+1}(s_i)}\subseteq O_j$.

For \textup{(iii)}, fix $i<k$ and an edge with vertices
$x_c=t_m^a{}^\frown c{}^\frown z$ for $c<a(m)$, where
$m\in[d_j,d_{j+1})$. All vertices extend $t_m^a\restr d_j$, and only
the $m$-th digit varies. Hence the sums in the definition of
$\theta_i^{j+1}$ take $a(m)$ consecutive values. Since
$a(m)\geq a(d_j)\geq |V_i|$, every residue modulo $|V_i|$ occurs.
In particular, for each $e<b(q_m)$ some $c<a(m)$ satisfies
\[
 \theta_i^{j+1}(x_c\restr d_{j+1})
   =y_m{}^\frown v^i_{m,e}{}^\frown w_i
   =t_{q_m}^b{}^\frown e{}^\frown 0^{h_j-q_m-1}{}^\frown w_i.
\]
This gives \textup{(iii)} with $q=q_m$ and
$v=0^{h_j-q_m-1}{}^\frown w_i$.

By \textup{(i)}, $\theta_i(x)$ is well defined and
$\theta_i(x)\restr\ell_j=\theta_i^j(x\restr d_j)$
for every $j\in\omega$.
Since $\ell_j\to\infty$, each $\theta_i$ is continuous.
By \textup{(ii)},
$\prod_{i<k}\theta_i[Y_a]\subseteq
\bigcap_j O_j\subseteq R$.

Fix $i<k$ and let $\langle x_c:c<a(m)\rangle$
be a $\mathcal G_a$-edge with splitting level
$m\geq d_0$.
Choose $j\in\omega$ such that
$d_j\leq m<d_{j+1}$.
By \textup{(iii)}, there are
$q\in[\ell_j,\ell_{j+1})$ and
$v\in\prod_{q<r<\ell_{j+1}}b(r)$ such that
for each $e<b(q)$ there is a $c_e<a(m)$ with
$\theta_i(x_{c_e})\restr\ell_{j+1}
=t_q^b{}^\frown e{}^\frown v$.
Since the $x_{c_e}$ agree on $[d_{j+1},\infty)$,
applying \textup{(i)} at every stage $r\geq j+1$
shows that their images under $\theta_i$ agree
on $[\ell_{j+1},\infty)$.
Hence
$\langle\theta_i(x_{c_e}):e<b(q)\rangle$
is a $\mathcal G_b$-edge with splitting level $q$, so
$\langle\theta_i(x_c):c<a(m)\rangle
\in\mathcal G_b^\uparrow$.
Thus each $\theta_i$ is a homomorphism from
$\mathcal G_a^{\geq d_0}$ to $\mathcal G_b^\uparrow$,
as required.

For \textup{(1)}, take $U=Y_b^k$ and
$p_i=\varnothing$ for all $i<k$.
Then $\ell_0=0$, $h(0)=1$, and
$M(0)=b(0)=a(0)$, so $d_0=0$.

For \textup{(2)}, we have
$M(\ell_0)=n=a(0)$, so $d_0=0$.
Since every $\mathcal G_n$-edge has $n$ distinct
vertices and $\mathcal G_n$ is invariant under
coordinate permutations,
$\mathcal G_n^\uparrow\cap Y_n^n=\mathcal G_n$.
Hence each $\theta_i$ is a homomorphism from
$\mathcal G_n$ to $\mathcal G_n$.
\end{proof}

\begin{proof}[Proof of Theorem~\resultref{thm:centered-vertex}]
The two alternatives are clearly mutually exclusive.
Indeed, if $\{C_j:j\in\omega\}$ witnessed \textup{(i)}
and $d$ and $f$ witnessed \textup{(ii)}, then
$\{f^{-1}[C_j]:j\in\omega\}$ would be a countable
cover of $Y_\ast$ by Borel
$\mathcal G_\ast^{\geq d}$-independent sets,
which is impossible by the argument
in~\cite[proof of Fact~1]{X2023}.

Suppose that \textup{(i)} fails.
By the Larson--Zapletal theorem, there are
$b\in\{2,3,\ldots\}^\omega$ and a continuous
homomorphism $g\colon Y_b\to P$ from
$\mathcal G_b$ to $\perp_P^{<\omega}$.

Since $a_\ast$ is increasing and unbounded, we may
apply Lemma~\lemref{lem:growing-rectangles} with
$a=a_\ast$, $k=1$, and $R=Y_b$.
We obtain $d\in\omega$ and a continuous homomorphism
$\theta\colon Y_\ast\to Y_b$ from
$\mathcal G_\ast^{\geq d}$ to $\mathcal G_b^\uparrow$.

Put $f=g\circ\theta$.
For every $e\in\mathcal G_\ast^{\geq d}$,
the set $\theta[\operatorname{ran}(e)]$ contains
a $\mathcal G_b$-edge whose image under $g$
has no common lower bound in $P$.
Hence $f[\operatorname{ran}(e)]$ has no common
lower bound in $P$.
Thus $d$ and $f$ witness \textup{(ii)}.
\end{proof}

\subsection{Countable Borel covers by centered sets}\label{subsec:finite-incompatibility}

We now prove the analogue of
Theorem~\resultref{thm:finite-dimensional}
for countable Borel covers by centered sets.

\begin{theorem}\label{thm:centered-dichotomy}
For every Borel poset $\mathbb P=(P,\leq)$ with Borel finite
compatibility relations, exactly one of the following holds.
\begin{enumerate}[label=\textup{(\roman*)}]
\item $\mathbb P$ is Borel $\sigma$-centered.
\item There is a continuous map $\Phi\colon P_\ast\to P$ that preserves
finite incompatibility.
\end{enumerate}
\end{theorem}

Suppose that \textup{(i)} of
Theorem~\resultref{thm:centered-dichotomy} fails
and that $P$ satisfies the Borel ccc.
By Theorem~\resultref{thm:centered-vertex}, there are
$L\in\omega$ and a continuous homomorphism
$f\colon Y_\ast\to P$ from
$\mathcal G_\ast^{\geq L}$ to $\perp_P^{<\omega}$.

As in Section~\ref{subsec:countable-linked-covers},
we seek a continuous choice of common lower bounds
of $\{f(\phi_i(x_i)):i<k\}$ for suitable continuous
maps $\phi_i\colon Y_\ast\to Y_\ast$.
We begin with the following analogue of
Lemma~\lemref{lem:products}.

\begin{lemma}\label{lem:centered-products}
Let $\mathbb P=(P,\leq)$ be a Borel poset satisfying
the Borel ccc and let $f\colon Y_\ast\to P$ be Borel.
Fix $1\leq k<\omega$ and $L\in\omega$.
Then for some $M\in\omega$ there are continuous
homomorphisms $\{\phi_i:i<k\}$ from
$\mathcal G_\ast^{\geq M}$ to
$(\mathcal G_\ast^{\geq L})^\uparrow$
and a continuous map $F\colon Y_\ast^k\to P$
such that, for every $\langle x_i:i<k\rangle\in Y_\ast^k$,
\[
 F(x_0,\ldots,x_{k-1})\leq f(\phi_i(x_i))
 \qquad\text{for all }i<k.
\]
\end{lemma}

\begin{proof}
As in the proof of Lemma~\lemref{lem:products},
choose a nonmeager $G_\delta$ set $D\subseteq Y_\ast^k$
and a continuous map $h\colon D\to P$ such that
$h(y_0,\ldots,y_{k-1})\leq f(y_i)$ for every
$\langle y_i:i<k\rangle\in D$ and every $i<k$.

Since $D$ is nonmeager, we may choose
$p_i\in T_{a_\ast}(L)$ for $i<k$ such that
$R=D\cap\prod_{i<k}N_{p_i}$ is nonmeager.

Applying Lemma~\lemref{lem:growing-rectangles}
to $R$ with $a=b=a_\ast$, we obtain $M\in\omega$
and continuous homomorphisms $\{\phi_i:i<k\}$
from $\mathcal G_\ast^{\geq M}$ to
$\mathcal G_\ast^\uparrow$ such that
$\prod_{i<k}\phi_i[Y_\ast]\subseteq R$.

Fix $i<k$ and let $e\in\mathcal G_\ast^{\geq M}$.
Choose $e'\in\mathcal G_\ast$ such that
$\operatorname{ran}(e')\subseteq
\phi_i[\operatorname{ran}(e)]\subseteq N_{p_i}$.
Since $|p_i|=L$, the splitting level of $e'$
is at least $L$.
Thus $\phi_i$ is a homomorphism from
$\mathcal G_\ast^{\geq M}$ to
$(\mathcal G_\ast^{\geq L})^\uparrow$.

Put $F=h\circ(\phi_0\times\cdots\times\phi_{k-1})$.
Then $F$ is continuous and, for every
$\langle x_i:i<k\rangle\in Y_\ast^k$,
\[
 F(x_0,\ldots,x_{k-1})
 \leq f(\phi_i(x_i))
 \qquad\text{for all }i<k.\qedhere
\]
\end{proof}

Our next goal is to find pairwise incompatible
conditions $\{q_j\in P:j\in\omega\}$ such that
no $\mathord\downarrow q_j$ is Borel $\sigma$-centered.

\begin{lemma}\label{lem:centered-cones}
Let $\mathbb P=(P,\leq)$ be a Borel poset satisfying
the Borel ccc.
Suppose that $P$ has Borel finite compatibility
relations and is not Borel $\sigma$-centered.
Then there are pairwise incompatible conditions
$\{q_j\in P:j\in\omega\}$ such that no
$\mathord\downarrow q_j$ is Borel $\sigma$-centered.
\end{lemma}

\begin{proof}
As in the proof of Corollary~\resultref{cor:countably-many-cones},
it suffices to find two such conditions.

By Theorem~\resultref{thm:centered-vertex}, choose
$L\in\omega$ and a continuous homomorphism
$h\colon Y_\ast\to P$ from $\mathcal G_\ast^{\geq L}$
to $\perp_P^{<\omega}$.
Applying Lemma~\lemref{lem:centered-products}
to $h$ with $k=2$, we obtain $M,\phi_0,\phi_1,F$.
Then $h\circ\phi_0$ and $h\circ\phi_1$ are homomorphisms
from $\mathcal G_\ast^{\geq M}$ to $\perp_P^{<\omega}$.

Put $m=M+2$ and fix an edge
$\langle x_i:i<m\rangle\in\mathcal G_\ast^{\geq M}$.
For $i<m$, put $a_i=h(\phi_0(x_i))$.

Let $j$ be the largest $r\leq m$ for which there are
$d\in\omega$ and a continuous homomorphism $v$
from $\mathcal G_\ast^{\geq d}$ to $\perp_P^{<\omega}$
such that
$v[Y_\ast]\subseteq\bigcap_{i<r}\mathord\downarrow a_i$.
The map $F(x_0,\cdot)$ witnesses $r=1$ with $d=M$.
Since the $a_i$ have no common lower bound,
we have $1\leq j<m$.

Fix $d$ and $v$ witnessing $j$.
Applying Lemma~\lemref{lem:centered-products}
to $v$ with $k=2$ and $L=d$, we obtain
$N,\psi_0,\psi_1,H$.
Then $v\circ\psi_0$ and $v\circ\psi_1$ are homomorphisms
from $\mathcal G_\ast^{\geq N}$ to $\perp_P^{<\omega}$.

We claim that $v(\psi_0(y))\perp a_j$ for some $y\in Y_\ast$.
Suppose otherwise.
As in the proof of Lemma~\lemref{lem:cones}, choose
a dense $G_\delta$ set $D\subseteq Y_\ast$ and a
continuous map $u\colon D\to P$ such that
$u(y)\leq v(\psi_0(y)),a_j$ for every $y\in D$.

Fix $s\in T_{a_\ast}(N)$ and apply
Lemma~\lemref{lem:growing-rectangles} to $D\cap N_s$
with $a=b=a_\ast$ and $k=1$.
As in the proof of Lemma~\lemref{lem:centered-products},
we obtain $d'\in\omega$ and a continuous homomorphism
$\theta$ from $\mathcal G_\ast^{\geq d'}$ to
$(\mathcal G_\ast^{\geq N})^\uparrow$ such that
$\theta[Y_\ast]\subseteq D\cap N_s$.
Then $u\circ\theta$ is a continuous homomorphism
from $\mathcal G_\ast^{\geq d'}$ to $\perp_P^{<\omega}$
and
$(u\circ\theta)[Y_\ast]\subseteq
\bigcap_{i\leq j}\mathord\downarrow a_i$.
Thus $d'$ and $u\circ\theta$ witness $r=j+1$,
contrary to the maximality of $j$.

Fix such a $y$ and put $p_0=v(\psi_0(y))$ and $p_1=a_j$.
The maps $H(y,\cdot)$ and $F(x_j,\cdot)$ are
continuous homomorphisms from $\mathcal G_\ast^{\geq N}$
and $\mathcal G_\ast^{\geq M}$, respectively,
to $\perp_P^{<\omega}$.
Since $H(y,x)\leq p_0$ and $F(x_j,x)\leq p_1$
for every $x\in Y_\ast$, neither
$\mathord\downarrow p_0$ nor $\mathord\downarrow p_1$
is Borel $\sigma$-centered, as in the proof of
Theorem~\resultref{thm:centered-vertex}.
\end{proof}

We next prove the analogue of
Lemma~\lemref{lem:finite-coordinate-map}
for $\mathcal G_\ast$.
As in Lemma~\lemref{lem:finite-coordinate-map},
we construct the map on $Y_\ast^k$ for later
use in Section~\ref{sec:injective}.

\begin{lemma}\label{lem:centered-blocks}
Let $\mathbb P=(P,\leq)$ be a Borel poset satisfying
the Borel ccc.
Suppose that $P$ has Borel finite compatibility
relations and is not Borel $\sigma$-centered.
For every $k\geq1$, there is a continuous map
$F\colon Y_\ast^k\to P$ such that $F[A]$ has
no common lower bound in $P$ whenever
$A\subseteq Y_\ast^k$ is finite and
$\{u(i):u\in A\}$ contains a $\mathcal G_\ast$-edge
for some $i<k$.
\end{lemma}

\begin{proof}
\emergencystretch=2em
Fix $k\geq1$.
By Lemma~\lemref{lem:centered-cones}, choose pairwise
incompatible conditions $\{q_\eta\in P:\eta\in 2^k\}$
such that no $\mathord\downarrow q_\eta$
is Borel $\sigma$-centered.

For each $\eta\in 2^k$, apply
Theorem~\resultref{thm:centered-vertex} and
Lemma~\lemref{lem:centered-products} in
$\mathord\downarrow q_\eta$ as in the proof of
Lemma~\lemref{lem:centered-cones}.
We obtain $M_\eta\in\omega$, continuous \mbox{homomorphisms}
${\{g_{\eta,i}:i<k\}}$ from $\mathcal G_\ast^{\geq M_\eta}$
to $\perp_P^{<\omega}$, and a continuous map
$F_\eta\colon Y_\ast^k\to\mathord\downarrow q_\eta$
such that ${F_\eta(u)\leq g_{\eta,i}(u(i))}$
for every $u\in Y_\ast^k$ and every $i<k$.

Put $M=\max_{\eta\in 2^k}M_\eta$ and define
$c\colon Y_\ast\to 2$ by
${c(x)=(\sum_{j<M}x(j))\!\bmod\! 2}$.
Note that $c$ takes both values on every
$\mathcal G_\ast$-edge that splits below $M$.

For $u\in Y_\ast^k$, put
\[
 \varepsilon(u)=\langle c(u(i)):i<k\rangle,
 \qquad F(u)=F_{\varepsilon(u)}(u).
\]
Since $\varepsilon$ is locally constant and each
$F_\eta$ is continuous, $F$ is continuous.

We now verify that $F$ is as desired.
Let $A\subseteq Y_\ast^k$ be finite and suppose that,
for some $i<k$, the set ${B=\{u(i):u\in A\}}$
contains a $\mathcal G_\ast$-edge $e$.

Suppose, towards a contradiction, that $F[A]$
has a common lower bound $p\in P$.
Then $p\leq F(u)\leq q_{\varepsilon(u)}$
for every $u\in A$.
Since the $q_\eta$ are pairwise incompatible,
$\varepsilon$ is constant on $A$, say with value $\eta$.

Thus $c$ is constant on $B$, so the splitting level
of $e$ is at least $M\geq M_\eta$.
Since $g_{\eta,i}$ is a homomorphism,
$g_{\eta,i}[B]$ has no common lower bound in $P$.
However,
\[
 p\leq F_\eta(u)\leq g_{\eta,i}(u(i))
 \qquad\text{for every }u\in A,
\]
a contradiction.
\end{proof}

We can now prove Theorem~\resultref{thm:centered-dichotomy}.

\begin{proof}[Proof of Theorem~\resultref{thm:centered-dichotomy}]
The two alternatives are mutually exclusive.
Indeed, a map as in \textup{(ii)} would pull back
a countable Borel centered cover of $P$ to one of
$\mathbb P_\ast$, contrary to
Proposition~\resultref{prop:xiao}\textup{(ii)}.

Suppose that \textup{(i)} fails.
If $P$ fails the Borel ccc, then \textup{(ii)} follows
as in the proof of Theorem~\resultref{thm:finite-dimensional}.

We may therefore assume that $P$ satisfies the Borel ccc.
Let $P_\ast=\bigsqcup_{j\in\omega}B_j$ be the clopen
partition given by Lemma~\lemref{lem:localization}
with $a=a_\ast$, where $B_j\subseteq[Y_\ast]^{k_j}$.
By Lemma~\lemref{lem:centered-cones}, choose pairwise
incompatible conditions $\{q_j\in P:j\in\omega\}$
such that no $\mathord\downarrow q_j$
is Borel $\sigma$-centered.

For each $j\in\omega$, apply
Lemma~\lemref{lem:centered-blocks}
to $\mathord\downarrow q_j$ with $k=k_j$ to obtain
a continuous map
$F_j\colon Y_\ast^{k_j}\to\mathord\downarrow q_j$.
Define $\Phi\colon P_\ast\to P$ by setting
$\Phi(c)=F_j(c)$ for $c\in B_j$.
Since the $B_j$ form a clopen partition of $P_\ast$,
$\Phi$ is continuous.

We now verify that $\Phi$ preserves finite incompatibility.
Let $\mathcal A\subseteq P_\ast$ be a finite family
with no common lower bound in $\mathbb P_\ast$.
Suppose, towards a contradiction, that
$\Phi[\mathcal A]$ has a common lower bound $p\in P$.
Then $p\leq q_j$ whenever
$\mathcal A\cap B_j\ne\varnothing$.
Since the $q_j$ are pairwise incompatible,
$\mathcal A\subseteq B_j$ for some $j\in\omega$
and $p\in\mathord\downarrow q_j$.

By Lemma~\lemref{lem:localization}, the set
$\{c(i):c\in\mathcal A\}$ contains a
$\mathcal G_\ast$-edge for some $i<k_j$.
By the choice of $F_j$, the set
$F_j[\mathcal A]=\Phi[\mathcal A]$ has no common
lower bound in $\mathord\downarrow q_j$,
a contradiction.
\end{proof}

\section{Injective versions of the countable-cover dichotomies}\label{sec:injective}

In this section, we show that the continuous maps in
Theorems~\resultref{thm:finite-dimensional}
and~\resultref{thm:centered-dichotomy}
can be chosen to be injective.
As the proofs in Sections~\ref{sec:finite-dimensional}
and~\ref{sec:centered} show, it suffices to obtain
injective maps $F$ in
Lemmas~\lemref{lem:finite-coordinate-map}
and~\lemref{lem:centered-blocks}.

\begin{lemma}\label{lem:injective-products}
Let $a\in\{2,3,\ldots\}^\omega$ be nondecreasing,
let $P$ be a Borel poset, and fix $1\leq k<\omega$.
Suppose that there is a continuous map
$F\colon Y_a^{k+1}\to P$ such that for every
finite $A\subseteq Y_a^{k+1}$, if
$\{u(i):u\in A\}$ contains a $\mathcal G_a$-edge
for some $i<k+1$, then $F[A]$ has no common
lower bound in $P$.
Then there is a continuous injection
$H\colon Y_a^k\to P$ such that for every
finite $A\subseteq Y_a^k$, if
$\{u(i):u\in A\}$ contains a $\mathcal G_a$-edge
for some $i<k$, then $H[A]$ has no common
lower bound in $P$.
\end{lemma}

\begin{proof}
Fix such a map $F$.
Put $X=Y_a$ and $\mathcal G=\mathcal G_a$.
Let
\[
 R=\{(p,y,z)\in X^k\times X^2:
 F(p,y)=F(q,z)\text{ for some }q\in X^k\}.
\]
Since $F$ is continuous, $R$ is the projection of
a closed subset of $X^k\times X^2\times X^k$
and hence is compact.

For $p\in X^k$, let $R_p=\{(y,z)\in X^2:(p,y,z)\in R\}$.
We claim that each $R_p$ is nowhere dense.
Otherwise, since $R_p$ is closed, it contains a
nonempty open rectangle $U\times V$.
Fix $y\in U$.
By Definition~\resultref{def:finite-g0}, $V$ contains
a $\mathcal G$-edge $\langle z_j:j<m\rangle$.
For each $j<m$, choose $q_j\in X^k$ such that
$F(q_j,z_j)=F(p,y)$.
The last coordinate projection of $A=\{(q_j,z_j):j<m\}$
contains a $\mathcal G$-edge, so $F[A]$ has no common
lower bound.
But $F[A]=\{F(p,y)\}$, a contradiction.

Fix a countable dense set $Q\subseteq X^k$.
Applying the Kuratowski--Mycielski theorem
\cite[Theorem~19.1]{K1995} to the meager set
$\bigcup_{p\in Q}R_p$, we obtain a Cantor set
$C\subseteq X$ such that $(y,z)\notin R_p$
for all $p\in Q$ and all distinct $y,z\in C$.

Put
\[
 D=\bigl\{p\in X^k:\forall y,z\in C\
 ((y,z)\in R_p\Rightarrow y=z)\bigr\}.
\]
Then $Q\subseteq D$.
The complement of $D$ in $X^k$ is the projection
onto $X^k$ of
\[
 B=\{(p,y,z)\in R:y,z\in C,\ y\ne z\}.
\]
Since $B$ is relatively open in the compact metrizable
space $R\cap(X^k\times C^2)$, it is $\sigma$-compact.
Thus $X^k\setminus D$ is $F_\sigma$, so $D$ is a
dense $G_\delta$ set.

By Lemma~\lemref{lem:growing-rectangles}\textup{(1)}
with $b=a$, there are continuous homomorphisms
\mbox{$\{\theta_i:i<k\}$} from $\mathcal G$ to
$\mathcal G^\uparrow$ such that
$\prod_{i<k}\theta_i[X]\subseteq D$.
Fix a homeomorphism $\beta\colon X^k\to C$.
For $u\in X^k$, put
\[
 \Theta(u)=\langle\theta_i(u(i)):i<k\rangle,
 \qquad H(u)=F(\Theta(u),\beta(u)).
\]
Then $H$ is continuous.
If $H(u)=H(v)$, then
$(\beta(u),\beta(v))\in R_{\Theta(u)}$.
Since $\Theta(u)\in D$, we have $\beta(u)=\beta(v)$
and hence $u=v$.

Finally, let $A\subseteq X^k$ be finite and suppose that
$\{u(i):u\in A\}$ contains a $\mathcal G$-edge
for some $i<k$.
Since $\theta_i$ is a homomorphism from $\mathcal G$
to $\mathcal G^\uparrow$, the set
$\{\theta_i(u(i)):u\in A\}$ also contains
a $\mathcal G$-edge.
By the hypothesis on $F$,
$H[A]=F[\{(\Theta(u),\beta(u)):u\in A\}]$
has no common lower bound in $P$.
\end{proof}

We can now prove Theorems~\resultref{thm:main-linked}
and~\resultref{thm:main-centered}.

\begin{theorem}\label{thm:injective-dichotomies}
Let $\mathbb P=(P,\leq)$ be a Borel poset.
\begin{enumerate}[label=\textup{(\alph*)}]
\item Fix $2\leq n<\omega$.
If $\mathbb P$ has Borel $n$-ary compatibility,
exactly one of the following holds.
\begin{enumerate}[label=\textup{(\roman*)},nosep]
\item $\mathbb P$ is Borel $\sigma$-$n$-linked.
\item There is a continuous injection
$\Phi\colon P_n\to P$ that preserves
finite incompatibility.
\end{enumerate}
\item If $\mathbb P$ has Borel finite compatibility
relations, exactly one of the following holds.
\begin{enumerate}[label=\textup{(\roman*)},nosep]
\item $\mathbb P$ is Borel $\sigma$-centered.
\item There is a continuous injection
$\Phi\colon P_\ast\to P$ that preserves
finite incompatibility.
\end{enumerate}
\end{enumerate}
\end{theorem}

\begin{proof}
We follow the proofs of
Theorems~\resultref{thm:finite-dimensional}
and~\resultref{thm:centered-dichotomy}.
If $P$ fails the Borel ccc, the map $\Phi$
constructed there is already injective.

Suppose that $P$ satisfies the Borel ccc.
For each $j\in\omega$, work in $\mathord\downarrow q_j$
and apply Lemma~\lemref{lem:finite-coordinate-map}
in \textup{(a)} or Lemma~\lemref{lem:centered-blocks}
in \textup{(b)} with $k=k_j+1$.
By Lemma~\lemref{lem:injective-products}
with $k=k_j$, we may then choose $F_j$
to be injective.

Since the sets $\mathord\downarrow q_j$
are pairwise disjoint, $\Phi$ is injective.
\end{proof}

\subsection*{Acknowledgements}
Jialiang He and Guangyin Ma were supported by the
National Natural Science Foundation of China
(Grant No.~12671002).
Yinhe Peng was partially supported by the
National Natural Science Foundation of China
(Grant No.~12571001).

\subsection*{Declaration of generative AI use}
The authors developed all the proofs in this paper
without the use of artificial intelligence.
During the preparation of the manuscript, the authors
used OpenAI's ChatGPT (GPT-6.2 Astra) to review the
draft, improve the exposition, and check the references.
The authors take full responsibility for the content
of the paper.

\raggedbottom

\end{document}